# Mean shadows of Borel sets: sharp stability and Petty's projection inequality

**Omri Abas**
Independent researcher, Kadima-Zoran, Israel
omri.abas1@gmail.com · ORCID 0009-0003-4857-0790

*In memory of my teacher, Amos Matalon*

## Abstract

Karasev, Petrunin and Plakhov proved that, among sets of given volume, balls minimize the mean shadow, that is, the average measure of the orthogonal projections onto hyperplanes. We prove a stability estimate with sharp exponent for this inequality and extend Petty's projection inequality to Borel sets of finite positive volume in $\mathbb{R}^n$. Both results concern the measures of the projections themselves. We characterize equality in each, including the effect of changes on null sets.

Let $M$ be the mean shadow of a set and $M_B$ that of a ball of equal volume. For the shadow deficit $e = (M/M_B)^{n/(n-1)} - 1$, the Fraenkel asymmetry is at most $C_n\sqrt{e}$ with explicit $C_n$ and optimal exponent. Pairing chord endpoints controls the convex hull of a selected subset and yields a proof of the sharp quantitative isoperimetric inequality that assumes neither the isoperimetric nor the Alexandrov-Fenchel inequalities. In the plane the optimal coefficient as $e \downarrow 0$ is $2\sqrt{(4-\pi)/\pi}$, the sharp perimeter coefficient divided by $\sqrt{2}$. We determine the leading term of the least deficit near maximal asymmetry for $n \geq 3$ and prove that the planar behavior differs.

For positive continuous directional weights we prove stability relative to the associated zonoid, again with the optimal exponent $1/2$. The weighted inequality combined with the convex case of Petty's inequality answers Gardner's question for hyperplane projections of compact sets in dimensions $n \geq 3$.

## 1. Introduction

For a Borel set $E \subset \mathbb{R}^n$, $n \geq 2$, the mean shadow is

$$\operatorname{shad} E = \int_{\mathbb{S}^{n-1}} \mathcal{H}^{n-1}(\pi_u E)\, d\sigma(u),$$

where $\pi_u$ is the orthogonal projection onto the hyperplane $u^\perp$ and $\sigma$ is the uniform probability measure on the unit sphere. It is defined for every Borel set, because the projections of a Borel set and the set of lines that meet it are measurable (see the proof of Lemma 2.1(1)). This was observed in [21, Proposition 2.1]. Let $\omega_k$ be the volume of the unit ball of $\mathbb{R}^k$. The mean shadow is monotone under inclusion, and by Cauchy's formula it equals $\omega_{n-1}/(n\omega_n)$ times the surface area for a convex body. For $n = 2$ it is the Favard length, normalized as a mean.

Karasev, Petrunin and Plakhov [21] proved that the ball minimizes mean shadow at fixed volume. Their motivation was a version of Newton's problem of minimal resistance with completely inelastic collisions. For a convex body the result is the isoperimetric inequality. For a disconnected set a single line can cross many components, yet the projection counts that line only once. This loss of information is the difficulty shared by the stability problem and the affine inequality below.

In geometrical room acoustics a line through a convex room $U$ represents a ray between wall reflections. Under the invariant measure conditioned on meeting $U$, the probability of hitting an obstacle $E \subset U$ is $\operatorname{shad} E/\operatorname{shad} U$ (Lemma 2.1). At fixed obstacle volume this is bounded below by the corresponding ratio for a ball. Theorem 2 shows that near this bound the obstacle differs from some ball of the same volume only by a set of small volume. In industrial acoustics, estimates of fitting density use the number of obstacles per unit volume and their average cross section [23]. For convex fittings in three dimensions Cauchy's formula gives a total cross section per unit volume of $\sum_i S_i/(4|U|)$, where $S_i$ is the surface area of fitting $i$. This sum counts all encounters. The probability above counts each line once, even if it meets several fittings.

To state the results we normalize as in [21]. For a Borel set $E$ put

$$V(E) = \frac{\mathcal{H}^n(E)}{\omega_n}, \qquad m(E) = \frac{\operatorname{shad} E}{\omega_{n-1}}, \qquad W(E) = m(E)^{n/(n-1)}. \tag{1}$$

We write $|E| = \mathcal{H}^n(E)$. A ball of radius $\rho$ has $V = W = \rho^n$, so $W(E)$ is the normalized volume of the ball with the same mean shadow as $E$. The inequality of [21, Theorem 1.1 and Corollary 1.3] reads $V(E) \le W(E)$. For $0 < |E| < \infty$ we define the *shadow deficit* and the *Fraenkel asymmetry*

$$e(E) = \frac{W(E)}{V(E)} - 1 \in [0, \infty], \qquad \alpha(E) = \inf\left\{\frac{|E \triangle B|}{|E|} : B \text{ a ball with } |B| = |E|\right\}.$$

There is an equivalent question about chords. For $0 < |E| < \infty$ and $m(E) < \infty$, condition the invariant measure on lines to meet $E$. By Fubini, the expected total length $\bar{L}(E)$ of the intersection satisfies

$$\bar{L}(E) = \frac{|E|}{\operatorname{shad} E}, \qquad 1 + e(E) = \left(\frac{\bar{L}(B_E)}{\bar{L}(E)}\right)^{n/(n-1)},$$

where $B_E$ is a ball of the same volume. Thus a nearly minimal mean shadow means a nearly maximal expected length, with all the pieces of the intersection added together.

The equality statements involve two conditions on $E$ and a convex body $C$. We record them together as

$$|E \triangle C| = 0, \qquad \mathcal{H}^{n-1}(\pi_u E \setminus \pi_u C) = 0 \quad \text{for almost every } u. \tag{2}$$

**Theorem 1 (equality).** Let $E \subset \mathbb{R}^n$ be Borel with $0 < |E| < \infty$. Then $e(E) = 0$ if and only if (2) holds for a closed ball $C$. If $E$ is compact, it then contains $C$.

**Theorem 2 (stability with sharp exponent).** For every $n \ge 2$ there is a constant $C_n$ such that every Borel set $E \subset \mathbb{R}^n$ with $0 < |E| < \infty$ satisfies

$$\alpha(E) \le C_n \, e(E)^{1/2}. \tag{3}$$

The exponent $1/2$ is optimal. One may take $C_n = 2\sqrt{\beta_n}$ with $\beta_n$ given by (11). This choice grows as a constant times $n^{n/2+9/4}$. Propositions B.1 and B.2 give smaller explicit bounds in dimensions two and three.

Let $C_n^{\mathrm{opt}}$ denote the least constant in (3). Its value is unknown. Proposition 9.1 and Appendix B give

$$\sqrt{n-1} \le C_n^{\mathrm{opt}}, \qquad \frac{4}{3} < C_2^{\mathrm{opt}} < 4, \qquad \frac{1}{\sqrt{\sqrt{2}-1}} \le C_3^{\mathrm{opt}} < 16.$$

Karasev, Petrunin and Plakhov [21, Theorem 1.1] proved the containment assertion for compact sets and suggested after [21, Corollary 1.3] that equality for a Borel set forces agreement with a ball up to a null set. The obstacle to passing to Borel sets is that compact subsets approximating an extremizer in volume need not attain equality. A uniform stability estimate removes this difficulty. Section 11 also gives a compactness proof of rigidity using the equality case of Minkowski's first inequality.

The projection condition in (2) matters. Adjoining a flat disc disjoint from a ball can increase its mean shadow without changing its volume. Conversely, if $|E \triangle C| = 0$, then Fubini's theorem on the lines parallel to $u$ gives

$$\mathcal{H}^{n-1}(\pi_u C \setminus \pi_u E) = 0 \quad \text{for every } u \in \mathbb{S}^{n-1}. \tag{4}$$

Indeed the fibers of $C$ over the relative interior of its projection have positive length, and the relative boundary of the projection is null. Thus the second condition excludes precisely the additional shadow that a null modification can create.

To the best of our knowledge, Theorem 2 is the first estimate that controls the Fraenkel asymmetry by the shadow deficit for arbitrary Borel sets of finite positive volume. It applies without any boundary regularity, even when the perimeter is infinite. For convex bodies such an estimate already follows from the quantitative isoperimetric inequality via Cauchy's formula. In general, a small distant component may leave the deficit almost unchanged while making the convex hull arbitrarily large. Thus even the first step of a proof by convexification requires a way to discard part of the set at a controlled cost.

**The deficit profile.** For $0 < s < 2$ define

$$e_{n\min}(s) = \inf\{e(E): E \subset \mathbb{R}^n \text{ Borel},\ 0 < |E| < \infty,\ \alpha(E) \geq s\}.$$

Near zero this profile measures the cost of a small change of shape. Near two, every ball of the prescribed volume captures only a small fraction of the set.

**Theorem 3 (the two ends of the profile).** Put $q = 1 - s/2$ and $L_{\mathrm{pl}} = 2\sqrt{(4-\pi)/\pi}$.

1. For planar Borel sets of finite positive area, $\alpha(E) \leq L_{\mathrm{pl}}\sqrt{e(E)} + O(e(E))$ uniformly as $e(E) \downarrow 0$. The coefficient is optimal and $e_{2\min}(s) = s^2/L_{\mathrm{pl}}^2 + O(s^3)$ as $s \downarrow 0$.
2. If $n \geq 3$, then $q^{1/(n-1)}(1 + e_{n\min}(s)) \to 1$ as $s \uparrow 2$.
3. In the plane $\pi^2/(64q) \leq 1 + e_{2\min}(s) \leq \lceil q^{-1} \rceil$ for every $0 < s < 2$, and $\limsup_{s \uparrow 2} q(1 + e_{2\min}(s)) < 1$.

The perimeter coefficient of Hall and Hayman [18] for convex sets and Cicalese and Leonardi [7] in general is $\sqrt{2}\, L_{\mathrm{pl}}$, since $e = 2\delta + \delta^2$ on planar convex bodies, where $\delta$ is the perimeter deficit defined below. Our convex estimate uses the inequality of Croce and Henrot [9]. The challenge is to preserve its coefficient when passing from a Borel set to a convex body. The error in the global argument for Theorem 2 is already of the size of the leading term. Section 9 recovers the coefficient by estimating the lengths of the chords that miss the selected set.

Two separated discs give a quotient $\alpha/\sqrt{e}$ strictly greater than $4/3$, whereas $L_{\mathrm{pl}} < 4/3$. A planar maximizing sequence must stay away from both endpoints of the profile (Corollary 9.9). At the other endpoint widely separated balls give the exact leading term in dimensions at least three. In the plane even a triangular array of discs has enough overlap in projection to lower that term strictly.

**The quantitative isoperimetric inequality.** For a set $E$ of finite perimeter $P(E)$ with $0 < |E| < \infty$, let $\delta(E) = P(E)/P(B_E) - 1$ be its isoperimetric deficit, where $B_E$ is a ball with $|B_E| = |E|$.

**Corollary 4 (quantitative isoperimetric inequality).** For every $n \geq 2$ there is a constant $C_n'$ such that every set $E \subset \mathbb{R}^n$ of finite perimeter with $0 < |E| < \infty$ satisfies $\alpha(E) \leq C_n' \delta(E)^{1/2}$.

Fusco, Maggi and Pratelli [13] proved Corollary 4 by symmetrization. Figalli, Maggi and Pratelli [11] used optimal transport and treated anisotropic perimeters as well. The selection principle of Cicalese and Leonardi [7] leads through regularity of perimeter quasi-minimizers to Fuglede's estimate for nearly spherical sets [12]. Other approaches include the proof of Cinti, Glaudo, Pratelli, Ros-Oton and Serra [8], which uses gradients of convex functions and covers homogeneous weights in convex cones, and the calibration argument of Hensel and Laux [20].

Here perimeter enters through a single comparison. On almost every line meeting the density-one representative $E^{(1)}$, smooth approximations to the indicator must rise to nearly one and return to zero. Counting this variation gives $e(E^{(1)}) \leq (1 + \delta(E))^{n/(n-1)} - 1$ (Lemma 10.1 and (13)). Thus Theorem 2 implies Corollary 4. The proof assumes neither the isoperimetric nor the Alexandrov-Fenchel inequalities. The convex isoperimetric bound used in Section 7 has already been proved in Section 5. Conversely, cutting a thin slab out of a ball creates two new faces while changing the shadow deficit by arbitrarily little (Remark 10.3).

For the perimeter deficit the proof in [11] gives polynomial dependence on dimension. In our argument the large factor for shadows enters when the diameter is raised to the power $n + 1$ in Lemma 6.5.

**Directional weights.** The same selection applies when directions have a nonuniform density. In this case the reference body is the zonoid $Z_f$ with support function $h_{Z_f}(x) = \frac{1}{2} \int |x \cdot w| f(w)\, d\sigma(w)$.

**Theorem 5 (weighted mean shadows).** Let $f$ be a positive continuous even function on $\mathbb{S}^{n-1}$. Every Borel set $E \subset \mathbb{R}^n$ satisfies

$$\int \mathcal{H}^{n-1}(\pi_w E)\, f(w)\, d\sigma(w) \ \geq\ n\, |Z_f|^{1/n}\, |E|^{(n-1)/n}.$$

If $0 < |E| < \infty$, equality holds if and only if (2) holds for a translate $C$ of a positive dilate of $Z_f$. If $E$ is compact, it then contains $C$.

For convex bodies this is Minkowski's first inequality with reference body $Z_f$ [31, §7.2]. For an ellipsoid $Z_f = \mathsf{T}B^n$ with $\mathsf{T}$ linear and invertible, the density is proportional to $|\mathsf{T}^{-1}w|^{-n-1}$ by the change of variables $u \mapsto \mathsf{T}u/|\mathsf{T}u|$ and uniqueness of the even generating measure [31, §3.5]. Lemma 12.1 then reduces the comparison to the unweighted case.

In the plane the inequality follows from the convex case. For compact sets of positive area the proof of [28, §8.1] gives a convex body with at least the same area and no larger projections onto lines. Inner approximation suffices for Borel sets. Another classical case, valid in all dimensions, is the coordinate projection inequality of Loomis and Whitney [26]. It corresponds to a measure supported on the coordinate axes. Section 11 proves the inequality for finite even directional measures whose supports span $\mathbb{R}^n$ and explains why rigidity can fail for atoms.

The main use of Theorem 5 here is for nonconvex sets in dimensions $n \geq 3$ with a nonellipsoidal reference body. To the best of our knowledge, no earlier result gives the inequality for such sets and all positive continuous weights. The extension to bounded measurable weights, which may be discontinuous or vanish, is essential for the next result. For positive continuous weights Corollary 11.7 gives stability with the optimal exponent $1/2$ in every dimension, with a constant that depends on $n$ and $f$ and is not explicit. The proof of the affine inequality needs only the weighted comparison.

**An affine consequence.** For a Borel set $E$ and $u \in \mathbb{S}^{n-1}$ put $a_E(u) = \mathcal{H}^{n-1}(\pi_u E)/\omega_{n-1}$. For a convex body $K$, $\omega_{n-1}a_K$ is the support function of the projection body of $K$, and Petty's projection inequality [29] reads $\int a_K^{-n}\, d\sigma \leq V(K)^{-(n-1)}$, with equality exactly for ellipsoids.

**Theorem 6 (Petty's projection inequality for Borel sets).** Every Borel set $E \subset \mathbb{R}^n$ with $0 < |E| < \infty$ satisfies

$$\int_{\mathbb{S}^{n-1}} a_E^{-n}\, d\sigma \leq V(E)^{-(n-1)}, \tag{5}$$

with $\infty^{-n} = 0$. Equality holds if and only if (2) holds for a solid ellipsoid $C$. If $E$ is compact, it then contains $C$.

Gardner [14, Problem 9.4] asked whether the affine quermassintegral inequalities conjectured by Lutwak [27] extend to arbitrary compact sets. With the normalization of [28], the quantity of order $k$ is

$$\mathcal{A}_k(E) = \omega_n \left( \int_{G(n,k)} \left( \frac{\mathcal{H}^k(\pi_L E)}{\omega_k} \right)^{-n} d\nu_k(L) \right)^{-1/n},$$

where $\nu_k$ is invariant probability on the $k$-dimensional linear subspaces and $\pi_L$ is orthogonal projection. The question is whether $\mathcal{A}_k(E) \geq \mathcal{A}_k(B_E)$. For $k = n - 1$ the right side is $\omega_n V(E)^{(n-1)/n}$, so this comparison is exactly (5). For a null compact set the lower bound is zero.

Milman and Yehudayoff [28, §§1 and 8.1] proved the convex case and the line case for compact sets. They left equality for lines open and identified hyperplanes in dimensions $n \geq 3$ as a remaining case. The September 2026 update of Gardner's problem list [15, Problem 9.4] still records all cases $2 \leq k \leq n - 1$ as open. Theorem 6 settles the case $k = n - 1 \geq 2$ and determines equality. In dimension two the inequality for compact sets is their line inequality. Here we also identify its extremizers and allow arbitrary Borel sets of finite positive area.

The choice of projection measure is crucial here. The affine inequalities of Zhang [33], Wang [32] and Lin [24] involve a boundary integral. For a smooth set it counts half the number of boundary crossings on each line. A line cutting two disjoint balls contributes twice to that integral and once to the measure of the projection. The negative power in (5) makes the bound for actual projections stronger, even for smooth disconnected sets.

Petty deduced his projection inequality from the Busemann-Petty centroid inequality [29], [14, Chapter 9]. When $\int a_E^{-n}\,d\sigma > 0$, the choice $f = a_E^{-n-1}$ makes $Z_f$ a dilate of the centroid body of the radial set with radial function $1/a_E$. When $E$ is convex this radial set is a dilate of its polar projection body. The new step is a weighted comparison of $E$ with a zonoid of the same volume, whose generating density is a multiple of $a_E^{-n-1}$. Inequality (23) compares the integrals of their projection measures against this weight. We apply the convex Petty inequality to that zonoid. Equality first determines the projection measures, and only then does Theorem 1, after a linear change of variables, identify the set itself.

**Related work.** Following [21] we call the part of the hull boundary belonging to a compact set Almgren's frontier, after [1]. Krummel and Maggi [22, Theorem 1.1] obtain linear control of volume distance and outer radius under a mean curvature bound and small perimeter excess. Here selection gives the curvature bound at contacts with smooth enclosing bodies. Proposition 7.4 gives the resulting outer radius estimate for the hull.

**Outline of the proof.** The selection, the cut at a contact and the comparison of Almgren's frontier with its Gauss image come from [21]. We quantify the selection and use the contact inequality on the support function side. Figure 1 shows the part of the hull that the Gauss image alone cannot control.

Normalize $V(E) = 1$, put $d = n - 1$ and take $0 < \tau \leq 1$ and $\varepsilon > 0$ with $e' = e(E) + 2\varepsilon < \tau$. A compact $K_1 \subset E$ resisting cuts for $(1 + \tau)V - W$ loses at most $e'/\tau$ in volume (Lemma 6.1). Dilate to $m(K) = 1$ and put $D = \operatorname{Conv} K$, $r = 1/(1 + \tau)$. At almost every normal an enclosing paraboloid touches $D$ at a point of $K$. Cutting there shows that each radius of curvature is at least $r/d$ and their sum is at least $dr$. The first bound gives a rolling ball and the second gives a nonnegative measure $\Theta = (\Delta_{\mathbb{S}} + d)(h_D - r)$.

Counting endpoints on $A = K \cap \partial D$ leaves only $O(\tau)$ lines that hit $K$ and have an endpoint on $M_* = \partial D \setminus A$. This count misses every line passing through $D$ without hitting $K$. Pairing the endpoints on $A$ bounds the diameter of $D$ (Proposition 6.4). A slab estimate then shows that a definite proportion of inward lines from each point of $M_*$ hit $K$ (Lemma 6.5). This controls the area of $M_*$ and thus the mass of $\Theta$.

Lemma 7.3 converts this mass into an enclosing radius $r + O(\tau)$ about the Steiner point. Undoing the dilation gives $\alpha(E) = O(e'/\tau + \tau)$. Balancing the two errors gives the square root. The finer estimates for the profile are separate from this proof and from the perimeter application.

Sections 10 to 12 treat perimeter, directional weights and the affine inequality. For positive continuous weights the role of Lemma 7.3 is taken by an estimate for the linearized operator of the zonoid (Lemma 11.6). Appendix A proves the cutting lemma. Appendix B gives the low-dimensional constants and uses the planar lower bound proved in Appendix C.

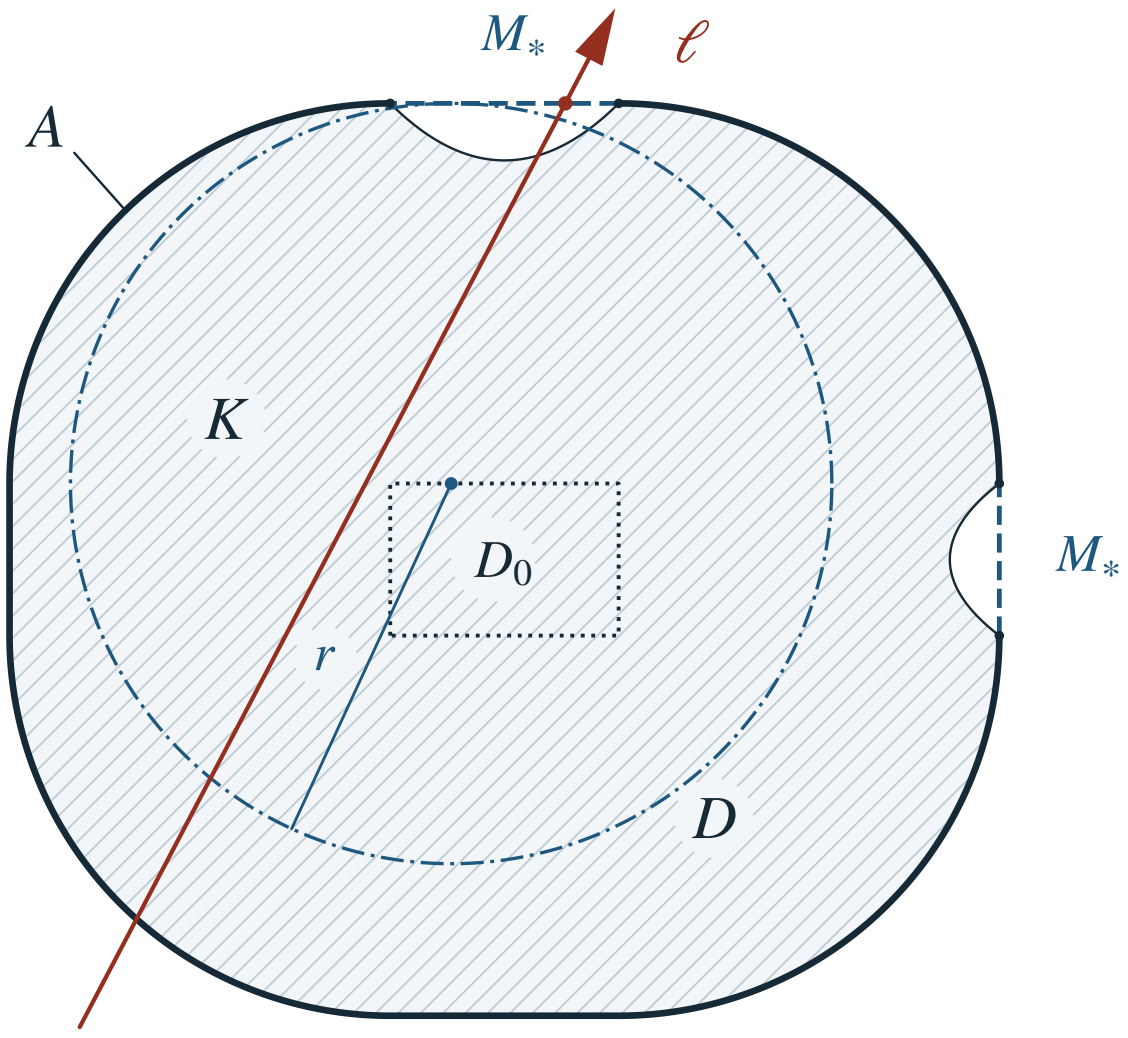

**Figure 1.** In the plane $d = 1$ and $r/d = r$. The hatched set $K$ meets its hull $D$ along $A$ (solid). The thin curves bound $K$ at the gaps. The dashed segments form $M_*$. The dotted rectangle bounds $D_0$, where $D = D_0 + (r/d)B^n$. The dash-dotted circle bounds a rolling disc of radius $r$ in $D$. Part of this disc lies outside $K$. The oriented line $\ell$ meets $K$ and exits through $M_*$. The gaps are exaggerated.

## 2. Notation and integral geometry

Throughout, $n \geq 2$ and $d = n - 1$. We write $\omega_k$ for the volume of the unit ball of $\mathbb{R}^k$, $du$ for surface measure on $\mathbb{S}^{n-1}$, of total mass $n\omega_n$, and $\sigma = du/(n\omega_n)$ for the uniform probability measure. For $u \in \mathbb{S}^{n-1}$, $\pi_u$ is the orthogonal projection onto $u^\perp$. For a Borel set $E$ we use the normalized quantities $V(E)$, $m(E)$, $W(E)$ of (1), and $|E| = \mathcal{H}^n(E)$. $B(x,t)$ and $\bar{B}(x,t)$ are the open and the closed ball of radius $t$ about $x$, and $B^n = \bar{B}(0,1)$. A convex body is a compact convex set with nonempty interior. For a convex body $D$, $h_D$ is its support function, and $\nu$ its outer unit normal, which is defined $\mathcal{H}^{n-1}$-almost everywhere on $\partial D$. Constants $c$ and $C$ in estimates, with or without indices, depend only on $n$ unless further arguments are shown. Unindexed ones may change from line to line.

An oriented line is a pair $\ell = (u, q)$ with $u \in \mathbb{S}^{n-1}$ and $q \in u^\perp$. It is the line $q + \mathbb{R}u$, traversed in the direction $u_\ell = u$. Let $\lambda$ be the product of $du$ and Lebesgue measure on $u^\perp$, and $\mu = \lambda/(n\omega_n\omega_{n-1})$. For a convex body $D$ and $\mu$-almost every line $\ell$ that meets $D$, the set $\ell \cap D$ is a nondegenerate segment.

**Lemma 2.1.** Let $D$ be a convex body.

1. For every Borel set $L \subset \mathbb{R}^n$, $\mu\{\ell : \ell \cap L \neq \emptyset\} = m(L)$.
2. For every Borel set $Y \subset \partial D$, $\int \#(Y \cap \ell)\, d\mu(\ell) = 2\,\mathcal{H}^{n-1}(Y)/(n\omega_n)$.
3. (Cauchy) $m(D) = \mathcal{H}^{n-1}(\partial D)/(n\omega_n)$.
4. The lines that meet $D$ but not its interior form a $\mu$-null set. Hence $\mu$-almost every line that meets a set $L \subset D$ meets $\partial D$ exactly at the two endpoints of $\ell \cap D$.

*Proof.* (1) The set of lines meeting $L$ is $\{(u,q) : q \in \pi_u L\}$, so its $\lambda$-measure is $\int \mathcal{H}^{n-1}(\pi_u L)\, du = n\omega_n \mathrm{shad}\, L$. This set is the image of the Borel set $\mathbb{S}^{n-1} \times L$ under the continuous map $(u,x) \mapsto (u, x - (x \cdot u)u)$ of $\mathbb{R}^n \times \mathbb{R}^n$, hence an analytic (Souslin) set and therefore measurable for the completion of $\lambda$ [3, §1.10]. One can restrict to the finite measures on lines meeting $B(0,k)$ and let $k$ increase. Fubini's theorem applies in local orthonormal frames on the completed product spaces. For each $u$ the projection $\pi_u L$ is measurable for the same reason.

(2) The number of intersections is measurable in the completed line space. For each $j$ the lines admitting $j$ distinct points of $Y$ form an analytic set, by projecting the corresponding Borel incidence relation. Now use the area formula for $\pi_u|_{\partial D}$, whose Jacobian is $|\nu \cdot u|$, together with $\int_{\mathbb{S}^{n-1}} |\nu \cdot u|\, du = 2\omega_{n-1}$.

(4) The projections of $\mathrm{int}\, D$ and of $D$ differ by a null subset of the relative boundary of $\pi_u D$, so $m(\mathrm{int}\, D) = m(D)$ by item 1. Item 3 follows from items 1 and 2 with $Y = \partial D$, and item 4. □

## 3. Selection and cutting

For $b > 0$ and a compact set $L$ put

$$\Phi_b(L) = b\,V(L) - W(L).$$

The following selection is the device of [21, §3].

**Lemma 3.1 (a compact set that resists cutting).** Let $K_0$ be compact with $\Phi_b(K_0) > 0$. There is a compact set $K \subset K_0$ such that

- (S0) $\Phi_b(K) \geq \Phi_b(K_0) > 0$. In particular, $V(K) > 0$ and $m(K) > 0$.
- (S1) $\Phi_b(L) < \Phi_b(K)$ for every compact set $L \subsetneq K$.
- (S2) Every nonempty relatively open subset of $K$ has positive volume.

*Proof.* Let $\mathfrak{F}$ be the family of compact sets $L \subset K_0$ with $\Phi_b(L) \geq \Phi_b(K_0)$, ordered by inclusion. Let $\mathcal{Z} \subset \mathfrak{F}$ be a nonempty chain with intersection $Z$, fix $\theta > 0$, and let $O \supset Z$ be open with $V(O) \leq V(Z) + \theta$. The compact sets $L \setminus O$, $L \in \mathcal{Z}$, form a chain with empty intersection, so one of them is empty. This $L$ satisfies $V(L) \leq V(Z) + \theta$, and $W(L) \geq W(Z)$ because the mean shadow is monotone. Hence $\Phi_b(Z) \geq \Phi_b(L) - b\theta \geq \Phi_b(K_0) - b\theta$ for every $\theta > 0$, and $Z \in \mathfrak{F}$. By Zorn's lemma $\mathfrak{F}$ has a minimal element $K$. Property (S0) holds because $\Phi_b(K) > 0$ forces $V(K) > 0$, and a set of positive volume has projections of positive measure. Every compact $L \subsetneq K$ lies outside $\mathfrak{F}$, so $\Phi_b(L) < \Phi_b(K_0) \leq \Phi_b(K)$, which is (S1). Removing from $K$ a nonempty relatively open null set would not decrease $\Phi_b$, so (S2) follows from (S1). □

The next lemma compares the volume and the mean shadow that are lost when a compact set is cut near a point where it touches the boundary of a convex body that contains it. It is [21, Lemma 3.2] in normalized form. We need it for convex bodies that are smooth only near the point of contact, and so we give the proof in Appendix A.

**Lemma 3.2 (cutting near a point of contact).** Let $C$ be a convex body and $K \subset C$ a compact set with $\partial C \cap K = \{p\}$. Assume that near $p$ the boundary $\partial C$ is a $C^2$ hypersurface with positive definite second fundamental form, and let $H_C$ be the trace of the second fundamental form at $p$. For $t > 0$ let $K_t = \{y \in K : \operatorname{dist}(y, \partial C) \geq t\}$. Then, as $t \downarrow 0$,

$$V(K) - V(K_t) \ \leq \ (1 + o(1)) \frac{n}{H_C} \left( m(K) - m(K_t) \right).$$

**Lemma 3.3 (enclosing bodies at exposed points).** Let $D$ be a convex body, $x \in \partial D$, and $u_0$ a unit vector with $D \subset \{(y - x) \cdot u_0 \leq 0\}$ and $D \cap \{(y - x) \cdot u_0 = 0\} = \{x\}$. Write $y = x + w - s\,u_0$ with $w \perp u_0$. Let $\Xi$ be a positive definite form on $u_0^\perp$ and $\varrho_3 > 0$ such that every $y \in D$ with $|w| < \varrho_3$ and $s < \varrho_3$ satisfies $s \geq \frac{1}{2} w^\top \Xi w$, with equality only for $y = x$. Then there is a convex body $C \supset D$ with $\partial C \cap D = \{x\}$ whose boundary near $x$ is the paraboloid $s = \frac{1}{2} w^\top \Xi w$.

*Proof.* Put $\phi(w) = \frac{1}{2} w^\top \Xi w$ and, for $\varrho_1 > 0$, $\psi(w) = \sup_{|v| \leq \varrho_1} \left( \phi(v) + \Xi v \cdot (w - v) \right)$. Then $\psi$ is convex, $\psi = \phi$ for $|w| \leq \varrho_1$, $\psi \leq \phi$, and $\psi(w) \leq \|\Xi\| \varrho_1 |w|$. The compact set $D' = D \cap (\{|w| \geq \varrho_3\} \cup \{s \geq \varrho_3\})$ does not contain $x$ and lies in $\{s \geq 0\}$. Since $D \cap \{s = 0\} = \{x\}$, the number $s_D = \min_{D'} s$ is positive (put $s_D = 1$ if $D' = \emptyset$). Choose $\varrho_1$ with $\|\Xi\| \varrho_1 \operatorname{diam} D < s_D$. Then every $y \in D \setminus \{x\}$ has $s > \psi(w)$, on $D'$ because $s \geq s_D > \psi(w)$, and on $D \setminus D'$ because $s \geq \phi(w) \geq \psi(w)$, where equality throughout forces $y = x$. The set $\Sigma = \{s \geq \psi(w)\}$ is convex. Put $C = \Sigma \cap \bar{B}(x, 2 \operatorname{diam} D + 1)$. A point of $D$ on $\partial C$ lies on $\partial \Sigma$, so it is $x$, and near $x$ the boundary of $C$ is the graph of $\phi$. □

From now on until the end of Section 5, $K$ is a set given by Lemma 3.1, $D = \operatorname{Conv} K$, and the comparison radius is

$$r = \frac{m(K)^{1/d}}{b}.$$

**Lemma 3.4 (curvature at contacts).** Let $C \supset K$ be a convex body with $\partial C \cap K = \{p\}$, whose boundary is $C^2$ near $p$ with positive definite second fundamental form. Then the trace of the second fundamental form at $p$ is at most $d/r$.

*Proof.* Let $K_t$ be as in Lemma 3.2 and put $\Delta V = V(K) - V(K_t)$, $\Delta m = m(K) - m(K_t)$. By (S2), $K \setminus K_t$ is a nonempty relatively open subset of $K$, so $\Delta V > 0$, and $K_t \subsetneq K$. As $t \downarrow 0$ the sets $K \setminus K_t$ shrink to $p$, so $\Delta V \to 0$. The sets $K_t$ increase to $K \setminus \{p\}$, so each projection $\pi_u K_t$ increases to a set that differs from $\pi_u K$ by at most one point, and $\Delta m \to 0$ by monotone convergence. By (S1) and the convexity of $x \mapsto x^{n/d}$,

$$b\,\Delta V > W(K) - W(K_t) \ \geq \ \frac{n}{d}\, m(K_t)^{1/d}\, \Delta m.$$

Insert $\Delta m \geq (1 + o(1)) \frac{H_C}{n} \Delta V$ from Lemma 3.2, divide by $\Delta V$ and let $t \downarrow 0$. This gives $b \geq \frac{1}{d} m(K)^{1/d} H_C$, that is $H_C \leq d/r$. □

## 4. An inner rolling ball and the first area measure

Let $h = h_D$. By Alexandrov's theorem [10, §6.4] and homogeneity, $h$ is twice differentiable at almost every $u \in \mathbb{S}^{n-1}$. For such $u$ let $Q(u)$ be the restriction of the Hessian $\nabla^2 h(u)$ to $u^\perp$. It is the matrix of the radii of curvature of $D$ at the boundary point with outer normal $u$.

**Proposition 4.1 (an inner rolling ball).**

1. For almost every $u \in \mathbb{S}^{n-1}$ one has $\operatorname{tr} \left( Q(u) + \gamma I \right)^{-1} \leq d/r$ for every $\gamma > 0$. Consequently $Q(u) \geq \frac{r}{d} I$ and $\operatorname{tr} Q(u) \geq d\,r$.
2. $D = D_0 + \frac{r}{d} B^n$ for a compact convex set $D_0$. In particular the outer normal is defined everywhere on $\partial D$, and it is $(d/r)$-Lipschitz.

*Proof.* The interior of $D$ is not empty, since $V(K) > 0$. Fix $u$ at which $h$ is twice differentiable. The face of $D$ with outer normal $u$ is $\{x\}$ with $x = \nabla h(u)$, so $x$ is an exposed point of $D$, and therefore $x \in K$. Write $Q = Q(u)$, take $\gamma > 0$ and put $Q_\gamma = Q + \gamma I$. The second-order expansion of $h$ at $u$ gives $\varrho_2 > 0$ such that, for $v \perp u$ with $|v| \le \varrho_2$,

$$h(u + v) \le x \cdot (u + v) + \frac{1}{2} v^\top \left( Q + \frac{\gamma}{2} I \right) v.$$

For $y = x + w - su \in D$ with $w \perp u$ this reads $w \cdot v - s \le \frac{1}{2} v^\top (Q + \frac{\gamma}{2} I) v$. If $|w| \le \varrho_2 \gamma$, the choice $v = Q_\gamma^{-1} w$ is admissible and gives

$$s \ge \frac{1}{2} w^\top Q_\gamma^{-1} w + \frac{\gamma}{4} \left| Q_\gamma^{-1} w \right|^2.$$

Thus the hypothesis of Lemma 3.3 holds with $\Xi = Q_\gamma^{-1}$ and $\varrho_3 = \varrho_2 \gamma$ since equality forces $w = 0$ and $s = 0$, that is $y$ in the face, so $y = x$. Lemmas 3.3 and 3.4 give $\operatorname{tr} Q_\gamma^{-1} \le d/r$. Hence every eigenvalue of $Q_\gamma$ is at least $r/d$, and $Q \ge \frac{r}{d} I$ as $\gamma \to 0$. By the inequality between the harmonic and the arithmetic mean of the eigenvalues, $\operatorname{tr} Q_\gamma \ge d^2 / \operatorname{tr} Q_\gamma^{-1} \ge dr$, and $\operatorname{tr} Q \ge dr$ as $\gamma \to 0$.

For item 2, both $h$ and $|\cdot|$ are positively homogeneous of degree one, so item 1 gives $\nabla^2 h \ge \frac{r}{d} \nabla^2 |\cdot|$ pointwise almost everywhere on $\mathbb{R}^n \setminus \{0\}$. The distributional Hessian of the convex function $h$ is a nonnegative matrix-valued measure whose absolutely continuous part is the pointwise Hessian [10, §§6.3-6.4]. Hence $\nabla^2 (h - \frac{r}{d} |\cdot|) \ge 0$ in the sense of distributions on $\mathbb{R}^n \setminus \{0\}$. Consequently $h - \frac{r}{d} |\cdot|$ is convex on every line that avoids the origin, and by continuity on every line. Being convex and positively homogeneous of degree one, it is the support function of a compact convex set $D_0$, and $D = D_0 + \frac{r}{d} B^n$. Every $x \in \partial D$ has $\operatorname{dist}(x, D_0) = \frac{r}{d}$ and $\nu(x) = \frac{d}{r} (x - p_{D_0} x)$, where $p_{D_0}$ is the nearest-point map, and $x \mapsto x - p_{D_0} x$ is $1$-Lipschitz. The function $\operatorname{dist}(\cdot, D_0)^2$ has Lipschitz gradient $2(x - p_{D_0} x)$, nonzero on the level $(r/d)^2$. Thus $\partial D$ is a $C^{1,1}$ hypersurface. □

Item 1 controls the sum of the radii of curvature, not only the smallest one, and this is what gives the sharp exponent in Theorem 2. It is used through the following measure. Let $\Delta_{\mathbb{S}}$ be the Laplace-Beltrami operator on $\mathbb{S}^{n-1}$. It acts on spherical harmonics of degree $j$ by the factor $-j(j + d - 1)$. We also write $h$ for the restriction of the support function to the sphere, which is Lipschitz.

**Proposition 4.2 (a one-sided bound for the first area measure).** The distribution

$$\Theta = (\Delta_{\mathbb{S}} + d)(h - r), \qquad \int \xi \, d\Theta := \int_{\mathbb{S}^{n-1}} (h - r) \, (\Delta_{\mathbb{S}} + d) \xi \, d\sigma \quad \left( \xi \in C^\infty(\mathbb{S}^{n-1}) \right),$$

is a nonnegative Radon measure on $\mathbb{S}^{n-1}$, of total mass $\Theta(\mathbb{S}^{n-1}) = d \, (\bar{h} - r)$, where $\bar{h} = \int h \, d\sigma$.

*Proof.* On $\mathbb{R}^n \setminus \{0\}$ the distributional Laplacian of $h$ is the trace of its distributional Hessian, a nonnegative Radon measure whose absolutely continuous part is $\operatorname{tr} \nabla^2 h$ [10, §§6.3-6.4]. At $x = tu$, with $u$ as in Proposition 4.1, homogeneity gives $\nabla^2 h(tu) = t^{-1} \nabla^2 h(u)$ and $\nabla^2 h(u) u = 0$, so this density is $t^{-1} \operatorname{tr} Q(u) \ge dr/t$. Since $\Delta |x| = d/|x|$ away from the origin, $\Delta (h - r|\cdot|) \ge 0$ in the sense of distributions on $\mathbb{R}^n \setminus \{0\}$.

Let $v$ be Lipschitz on the sphere, $\mathfrak{g}(tu) = t \, v(u)$, and $\psi(tu) = \chi(t) \xi(u)$ with $\chi \in C_c^\infty((0, \infty))$ and $\xi \in C^\infty(\mathbb{S}^{n-1})$. In polar coordinates $dx = t^d \, dt \, du$ and $\Delta \psi = \chi'' \xi + \frac{d}{t} \chi' \xi + t^{-2} \chi \, \Delta_{\mathbb{S}} \xi$. Integrating by parts in $t$, $\int t^{d+1} \chi'' \, dt = d(d + 1) \int t^{d-1} \chi \, dt$ and $d \int t^d \chi' \, dt = -d^2 \int t^{d-1} \chi \, dt$, and therefore

$$\int_{\mathbb{R}^n} \mathfrak{g} \, \Delta \psi \, dx = \int_0^\infty t^{d-1} \chi \, dt \cdot \int_{\mathbb{S}^{n-1}} v \, (\Delta_{\mathbb{S}} + d) \xi \, du. \tag{6}$$

Apply this with $v = h - r$ and $\chi \ge 0$, $\chi \ne 0$. The nonnegativity of $\Delta (h - r|\cdot|)$ gives $\int \xi \, d\Theta \ge 0$ for every $\xi \ge 0$, and a nonnegative distribution is a nonnegative Radon measure. Testing with $\xi = 1$ gives the total mass. □

By a theorem of Berg [2, Théorème 5.1], the distribution $\frac{1}{d} (\Delta_{\mathbb{S}} + d) h_D$ is the first area measure $S_1(D, \cdot)$ of the convex body $D$, up to the normalization of the measures. When $h_D$ is $C^2$ on the sphere, the density of $S_1(D, \cdot)$ with respect to $du$ is $\operatorname{tr} Q / d$, the mean radius of curvature [31, §4.2]. In this sense Proposition 4.2 states $S_1(D, \cdot) \ge r \, S_1(B^n, \cdot)$. The proofs below use only the distributional form.

## 5. Almgren's frontier and the inequality for compact sets

Let $A = K \cap \partial D$ be Almgren's frontier, as in [21]. Let $M_* = \partial D \setminus A$, and put $a = \mathcal{H}^{n-1}(A)/(n\omega_n)$.

**Proposition 5.1.** $\mathcal{H}^{n-1}(A) \geq n\omega_n r^d$. Moreover, $G \leq r^{-d}$ at $\mathcal{H}^{n-1}$-almost every point of $A$, where $G$ is the Jacobian of the Gauss map.

*Proof.* By Proposition 4.1, $\partial D$ is a $C^{1,1}$ hypersurface and the Gauss map $\nu$ is Lipschitz. At $\mathcal{H}^{n-1}$-almost every point $x$ the map $\nu$ is differentiable, with symmetric differential $S_x \geq 0$ and Jacobian $G(x) = \det S_x$, and $\partial D$ has a second-order expansion at $x$. For almost every $u \in \mathbb{S}^{n-1}$ the set $\nu^{-1}(u)$ is a single exposed point of $D$, hence a point of $K$, hence a point of $A$. The area formula gives

$$\int_A G \, d\mathcal{H}^{n-1} = \int_{\mathbb{S}^{n-1}} \#\left(A \cap \nu^{-1}(u)\right) du \geq n\omega_n.$$

Let $x \in A$ be a point of differentiability with $G(x) > 0$. Then $x$ is exposed since a second point of $D$ in the supporting hyperplane would put a segment with endpoint $x$ into $\partial D$, along which $\nu$ is constant, and force a zero eigenvalue of $S_x$. Let $g$ be the convex $C^{1,1}$ function whose graph over the tangent hyperplane at $x$ is $\partial D$ near $x$, in the coordinates $y = x + w - s\,\nu(x)$ of Lemma 3.3. For small $\varrho_3$ the points of $D$ with $|w| < \varrho_3$ and $0 \leq s < \varrho_3$ are those with $g(w) \leq s < \varrho_3$, and $g(w) = \frac{1}{2} w^\top S_x w + o(|w|^2)$. So for every positive definite $S' < S_x$ and small $\varrho_3$ we have $g(w) \geq \frac{1}{2} w^\top S' w$, with equality only at $w = 0$. Thus the hypothesis of Lemma 3.3 holds at $x$ with $\Xi = S'$, and Lemma 3.4 gives $\operatorname{tr} S' \leq d/r$. Letting $S' \uparrow S_x$ and using the inequality of the arithmetic and geometric means, $G(x) \leq (\operatorname{tr} S_x/d)^d \leq r^{-d}$. Hence $n\omega_n \leq r^{-d} \mathcal{H}^{n-1}(A)$. □

**Corollary 5.2.** Let $X$ be the set of oriented lines $\ell$ that meet $K$ and for which at least one endpoint of $\ell \cap D$ lies outside $A$, and put $\eta = \mu(X)$. Then

$$r^d \leq a \leq m(K), \qquad \eta \leq 2\left(m(K) - a\right) \leq 2\,m(K)\left(1 - b^{-d}\right).$$

*Proof.* The lines meeting $K$ form a closed set, and chord endpoints vary continuously on the open set of lines meeting $\operatorname{int} D$. The remaining lines meeting $D$ form a null set by Lemma 2.1(4). Thus $X$ is $\mu$-measurable. By Lemma 2.1(2), $\int \#(A \cap \ell) \, d\mu = 2a$. Lines that miss $K$ contribute nothing. By Lemma 2.1(4), almost every line that meets $K$ meets $\partial D$ only at the two endpoints, so it contributes at most $2$, and at most $1$ if it lies in $X$. With Lemma 2.1(1) this gives $2a \leq 2m(K) - \eta$. Finally use Proposition 5.1 and $r^d = m(K)\,b^{-d}$. □

**Proposition 5.3 (the inequality of [21]).** Every Borel set $E \subset \mathbb{R}^n$ satisfies $V(E) \leq W(E)$.

*Proof.* First let $E = K_0$ be compact. If $V(K_0) = 0$ there is nothing to prove. Otherwise suppose that $W(K_0) < V(K_0)$. Choose $b$ with $W(K_0)/V(K_0) < b < 1$, so that $\Phi_b(K_0) > 0$, and let $K$ be given by Lemma 3.1. Corollary 5.2 gives $m(K)\,b^{-d} = r^d \leq m(K)$, and since $m(K) > 0$ this forces $b \geq 1$, a contradiction. For a Borel set $E$ take compact sets $K_j \subset E$ with $V(K_j) \to V(E)$, and use $W(K_j) \leq W(E)$. □

**Lemma 5.4 (area comparison on the frontier).** For every nonnegative Borel function $\psi$ on the sphere,

$$\int_A \psi(\nu) \, d\mathcal{H}^{n-1} \geq r^d \int_{\mathbb{S}^{n-1}} \psi(u) \, du.$$

In particular, if $z \in D$ and $h_{D-z} \geq t \geq 0$, then

$$\frac{1}{n\omega_n} \int_A (x - z) \cdot \nu \, d\mathcal{H}^{n-1} \geq r^d \bar{h} + t(a - r^d).$$

*Proof.* Almost every normal has exactly one preimage in $A$. Hence the integral of $\psi$ on the sphere is the integral of $\psi(\nu)G$ over $A$. Apply Proposition 5.1, then take $\psi = h_{D-z} - t$ and integrate the constant $t$ exactly. Translation does not change the mean support. □

The selection, the cut and the comparison of Almgren's frontier with its Gauss image follow [21, §3]. Here the inner rolling ball of Proposition 4.1 replaces their parallel bodies and [21, Lemma 3.1], so that nothing from [21] is used that is not proved in this paper.

## 6. Diameter and missing boundary near equality

In Sections 6 and 7 we consider a Borel set $E$ with $0 < |E| < \infty$ and $e = e(E) < 1$. Larger deficits are covered by $\alpha \leq 2$ in Section 8. By dilation we may assume $V(E) = 1$, so $W(E) = 1 + e$. We fix

$$\tau \in (0, 1], \qquad \varepsilon > 0 \text{ with } e' := e + 2\varepsilon < \tau, \qquad b = 1 + \tau,$$

a compact set $K_0 \subset E$ with $V(K_0) \geq 1 - \varepsilon$, and a set $K_1 \subset K_0$ given by Lemma 3.1. Lemma 3.1 applies, because $W(K_0) \leq W(E)$ and $\tau \leq 1$ give

$$\Phi_b(K_0) \geq (1 + \tau)(1 - \varepsilon) - (1 + e) \geq \tau - e - 2\varepsilon = \tau - e' > 0.$$

**Lemma 6.1.** $0 \leq 1 - V(K_1) \leq e'/\tau$, and $W(K_1) \leq 1 + e' - (1 + \tau)\left(1 - V(K_1)\right)$.

*Proof.* Proposition 5.3 gives $W(K_1) \geq V(K_1)$, hence $\tau V(K_1) \geq \Phi_b(K_1) \geq \Phi_b(K_0) \geq \tau - e'$. Also $V(K_1) \leq V(E) = 1$. Moreover $W(K_1) = (1 + \tau)V(K_1) - \Phi_b(K_1) \leq (1 + \tau)V(K_1) - \tau + e'$, which is the second claim. □

Since $\Phi_b(sL) = s^n \Phi_b(L)$ for $s > 0$, properties (S1) and (S2), and the consequences $\Phi_b > 0$, $V > 0$, $m > 0$ of (S0), are invariant under dilations, and Sections 3 to 5 use no other property of the selected set. We therefore work with the dilate $K = m(K_1)^{-1/d} K_1$, for which

$$m(K) = 1, \qquad r = \frac{1}{1 + \tau}.$$

In the rest of this section and in Sections 7 to 9 and Appendix B, $D$, $A$, $M_*$, $a$, $X$ and $\eta$ refer to this $K$. We put

$$a_* = \frac{\mathcal{H}^{n-1}(M_*)}{n\omega_n}, \qquad \delta_A = 1 - a.$$

**Lemma 6.2.** $V(K) > r$, $r^d \leq a \leq 1$, $0 \leq \delta_A \leq d\tau$, $\eta \leq 2\delta_A$, $m(D) = a + a_*$, and $D = D_0 + \rho B^n$ for a compact convex set $D_0$, where $\rho = r/d$.

*Proof.* $\Phi_b(K) > 0$ and $W(K) = 1$ give $V(K) > 1/b = r$. Corollary 5.2 with $m(K) = 1$ gives $r^d \leq a \leq 1$ and $\eta \leq 2\delta_A$, and $\delta_A \leq 1 - (1 + \tau)^{-d} \leq d\tau$. Lemma 2.1(3) gives $m(D) = a + a_*$, and Proposition 4.1(2) gives the last claim. □

Write $dS$ for $d\mathcal{H}^{n-1}$ on $\partial D$. In (7) and Lemma 6.3 below we use that $\partial D$ is $C^1$, so that its outer normal $\nu$ is defined at every point of $\partial D$ (Proposition 4.1(2)). For an oriented line $\ell$ that meets the interior of $D$ let $x_\ell$ and $y_\ell$ be the first and the last point of $\ell \cap D$, its *entry point* and its *exit point*. By Lemma 2.1(4), $\mu$-almost every line that meets $D$ meets its interior. As in Lemma 2.1(2), the area formula for $\pi_u$ restricted to $\partial D$ gives, for every Borel function $F \geq 0$ on $\partial D \times \mathbb{S}^{n-1}$,

$$\int F(x_\ell, u_\ell) \, d\mu = \frac{1}{n\omega_n\omega_{n-1}} \int_{\partial D} \int_{\{u \cdot \nu(x) < 0\}} F(x, u) \, |u \cdot \nu(x)| \, du \, dS(x), \tag{7}$$

and likewise at the exit with $u \cdot \nu > 0$. Indeed a strictly inward direction enters the interior, while a tangent line lies in a supporting plane. All line integrals here are over lines meeting the interior. The identities extend to bounded signed functions. Since $\int_{\{u \cdot \nu < 0\}} |u \cdot \nu| \, du = \omega_{n-1}$, lines entering through a Borel set $Y \subset \partial D$ have measure $\mathcal{H}^{n-1}(Y)/(n\omega_n)$.

**Lemma 6.3 (pairs of boundary points).** For every Borel function $F \geq 0$ on $\partial D \times \partial D$,

$$\int F(x_\ell, y_\ell) \, d\mu(\ell) = \frac{1}{n\omega_n\omega_{n-1}} \int_{\partial D} \int_{\partial D} F(x, y) \, \frac{|u \cdot \nu(x)| \, |u \cdot \nu(y)|}{|y - x|^{n-1}} \, dS(y) \, dS(x),$$

where $u = (y - x)/|y - x|$ for $x \neq y$ and the integrand on the right is read as $0$ for $y = x$.

*Proof.* By (7) the left side is $\frac{1}{n\omega_n\omega_{n-1}} \int_{\partial D} \int_{\{u \cdot \nu(x) < 0\}} F\left(x, y(x, u)\right) |u \cdot \nu(x)| \, du \, d\mathcal{H}^{n-1}(x)$, where $y(x, u)$ is the exit point of the line through $x$ in the direction $u$. Fix $x \in \partial D$. A ray from $x$ in a direction $u$ with $u \cdot \nu(x) < 0$ enters the interior of $D$, so it meets $\partial D \setminus \{x\}$ exactly at $y(x, u)$. Conversely, every $y \in \partial D \setminus \{x\}$ for which the open segment $(x, y)$ meets the interior of $D$ is $y(x, u)$ for $u = (y - x)/|y - x|$. If instead $(x, y) \subset \partial D$, the segment lies in the tangent hyperplane at $y$, since $\partial D$ is $C^1$, so $u \cdot \nu(y) = 0$ and $y$ contributes nothing. The radial projection $y \mapsto (y - x)/|y - x|$ is locally Lipschitz on $\partial D \setminus \{x\}$ with Jacobian $|u \cdot \nu(y)|/|y - x|^{n-1}$, and by the above it is injective on the set of $y$ with $u \cdot \nu(y) \neq 0$. The area formula for this map gives the claim. □

For background on the invariant line measure see Santaló [30]. The proof fixes the normalization of the two-point formula used here. Put

$$b_n = \frac{n\omega_n}{2\omega_{n-1}}, \qquad T_n = b_n^{1/d}.$$

The identity $1/b_n = \int |u \cdot u_0| \, d\sigma(u)$ for any fixed unit $u_0$ gives $b_n \geq 1$ and $T_n \geq 1$. Also $\omega_n \leq 2\omega_{n-1}$ by enclosing $B^n$ in a cylinder of height two over $B^{n-1}$.

**Proposition 6.4 (the diameter).** Let $\bar{h}$ be the mean of $h_D$ with respect to $\sigma$. For every $z \in D$,

$$\frac{\omega_n}{\omega_{n-1}} r^d \, \bar{h} \leq T_n \, a^{1+1/d} + 2\delta_A \max_{y \in D} |y - z|. \tag{8}$$

Consequently, since $a \leq 1$,

$$\left( r^d - 2n\delta_A \right) \operatorname{diam} D \leq nT_n - \left( \frac{n\omega_n}{\omega_{n-1}} - 2 \right) \frac{r^n}{d},$$

and if $(2n+1)d\tau < 1$, then $\operatorname{diam} D \leq nT_n / \left( 1 - (2n+1)d\tau \right)$.

*Proof.* Fix $z \in D$ and put

$$I_z = \int \left[ \mathbf{1}_A(y_\ell) \, (y_\ell - z) \cdot u_\ell - \mathbf{1}_A(x_\ell) \, (x_\ell - z) \cdot u_\ell \right] d\mu(\ell).$$

By (7), applied to both terms, the contribution of a point $x \in A$ is $\frac{1}{n\omega_n\omega_{n-1}} \int_{\mathbb{S}^{n-1}} \left( (x - z) \cdot u \right) \left( u \cdot \nu(x) \right) \, du$. Since $\int_{\mathbb{S}^{n-1}} u \otimes u \, du = \omega_n I$,

$$I_z = \frac{1}{n\omega_{n-1}} \int_A (x - z) \cdot \nu(x) \, d\mathcal{H}^{n-1}(x).$$

Applying Lemma 5.4 with $t = 0$ gives $I_z \geq (\omega_n/\omega_{n-1}) \, r^d \, \bar{h}$.

We bound $I_z$ from above. If both endpoints of $\ell \cap D$ lie in $A$, the integrand is the length $|y_\ell - x_\ell|$ of the chord. If exactly one lies in $A$, the integrand is at most $\max_{y \in D} |y - z|$. Such a line meets $K$ at that endpoint and lies in $X$, so these lines have measure at most $\eta \leq 2\delta_A$. If neither lies in $A$, the integrand is 0. Let $\mathsf{AA}$ be the set of lines with both endpoints in $A$. It is contained in the set of lines that enter $D$ through $A$, which has measure $a \leq 1$. By Lemma 6.3 with $F(x, y) = |y - x|^d \, \mathbf{1}_A(x) \mathbf{1}_A(y)$,

$$\int_{\mathsf{AA}} |y_\ell - x_\ell|^d \, d\mu = \frac{1}{n\omega_n\omega_{n-1}} \int_A \int_A |u \cdot \nu(x)| \, |u \cdot \nu(y)| \, dS(y) \, dS(x).$$

On a chord, $u \cdot \nu(x) \leq 0 \leq u \cdot \nu(y)$, so $|u \cdot \nu(x)| \, |u \cdot \nu(y)| \leq \frac{1}{4} \left( u \cdot (\nu(y) - \nu(x)) \right)^2 \leq \frac{1}{4} |\nu(y) - \nu(x)|^2$. Moreover $\int_A \int_A |\nu(y) - \nu(x)|^2 = 2\mathcal{H}^{n-1}(A)^2 - 2 \left| \int_A \nu \right|^2 \leq 2\mathcal{H}^{n-1}(A)^2$. With $\mathcal{H}^{n-1}(A) = n\omega_n a$ this gives $\int_{\mathsf{AA}} |y_\ell - x_\ell|^d \, d\mu \leq T_n^d \, a^2$, and by Hölder's inequality and $\mu(\mathsf{AA}) \leq a$,

$$\int_{\mathsf{AA}} |y_\ell - x_\ell| \, d\mu \leq \left( T_n^d a^2 \right)^{1/d} a^{1-1/d} = T_n \, a^{1+1/d}.$$

This proves (8).

For the second inequality, apply (8) with a point $z \in D$, and bound $a^{1+1/d} \leq 1$ and $\max_{y \in D} |y - z| \leq \operatorname{diam} D$. A segment of length $L$ has mean support $L\omega_{n-1}/(n\omega_n)$. The set $D_0$ has diameter $\operatorname{diam} D - 2\rho$ and contains a segment of that length, so $\bar{h} = \rho + \bar{h}_{D_0} \geq \rho + (\operatorname{diam} D - 2\rho) \, \omega_{n-1}/(n\omega_n)$. Inserting this into (8), multiplying by $n$ and using $r^d \rho = r^n/d$ proves the diameter estimate. Its final term is nonpositive since $n\omega_n \geq 2\omega_{n-1}$. Finally $r^d = (1 + \tau)^{-d} \geq 1 - d\tau$ and $2n\delta_A \leq 2nd\tau$ by Lemma 6.2, so $r^d - 2n\delta_A \geq 1 - (2n+1)d\tau$. □

**Lemma 6.5 (the missing boundary).**

$$a_* \leq \frac{n\omega_{n-1}}{(n+1) \, \omega_n} \, \frac{(\operatorname{diam} D)^{n+1}}{V(K)^2} \, \delta_A. \tag{9}$$

*Proof.* For $y \in M_*$ let $\mathsf{b}(y)$ be the integral of $|u \cdot \nu(y)| \, du$ over the directions $u$ with $u \cdot \nu(y) < 0$ for which the ray from $y$ in the direction $u$ meets $K$. The lines that meet $K$ have measure $m(K) = 1$. Those that enter $D$ through $A$ have measure $a$, and all of them meet $K$. So the lines that meet $K$ and enter $D$ through $M_*$ have measure $1 - a = \delta_A$, and by (7)

$$\frac{1}{n\omega_n\omega_{n-1}} \int_{M_*} \mathsf{b}\, d\mathcal{H}^{n-1} = \delta_A.$$

Fix $y \in M_*$ and put $s(x) = (y - x) \cdot \nu(y)$. It is nonnegative on $D$. For $t > 0$, slice the slab $\{x \in K : s(x) \leq t\}$ along a direction $u$ with $u \cdot \nu(y) > 0$. Each fiber has length at most $t/(u \cdot \nu(y))$, so $(u \cdot \nu(y))\,|\{x \in K : s(x) \leq t\}| \leq t\,\mathcal{H}^{n-1}(\pi_u K)$. Integrating over these $u$, and using $\int_{\{u \cdot \nu > 0\}} u \cdot \nu\, du = \omega_{n-1}$ and $\int_{\{u \cdot \nu > 0\}} \mathcal{H}^{n-1}(\pi_u K)\, du = \frac{1}{2} n\omega_n\omega_{n-1} m(K)$, we get

$$\left|\{x \in K : s(x) \leq t\}\right| \leq \tfrac{1}{2} n\omega_n\, t.$$

Hence, by the layer cake formula,

$$\int_K s\, dx \geq \int_0^{2|K|/(n\omega_n)} \left(|K| - \tfrac{1}{2} n\omega_n t\right) dt = \frac{|K|^2}{n\omega_n} = \frac{\omega_n V(K)^2}{n}.$$

On the other hand, in polar coordinates about $y$, a point $x = y + tu$ of $K$ has $s(x) = t\,|u \cdot \nu(y)|$ and $t \leq \operatorname{diam} D$, so

$$\int_K s\, dx \leq \int |u \cdot \nu(y)| \int_0^{\operatorname{diam} D} t^n\, dt\, du = \frac{(\operatorname{diam} D)^{n+1}}{n+1}\, \mathsf{b}(y),$$

where the outer integral is over the directions that define $\mathsf{b}(y)$. Thus $\mathsf{b} \geq (n+1)\omega_n V(K)^2 / \left(n(\operatorname{diam} D)^{n+1}\right)$ on $M_*$. Integrating over $M_*$, whose area is $n\omega_n a_*$, gives (9). □

**Corollary 6.6.** Put $L_n = nT_n$ and

$$P_n = \frac{n\omega_{n-1}}{(n+1)\,\omega_n} \exp(1)\, L_n^{n+1}.$$

If $(n+4)(2n+1)d\tau \leq 1$, then $a_* \leq P_n\delta_A$ and $m(D) \leq 1 + (P_n - 1)\,d\tau$.

*Proof.* Put $x = (2n+1)d\tau \leq 1/(n+4)$. Proposition 6.4 gives $\operatorname{diam} D \leq L_n/(1-x)$. By Lemma 6.2, $V(K)^{-1} < 1 + \tau \leq (1-x)^{-1}$, because $(1+\tau)(1-x) \leq 1$. Hence

$$\frac{(\operatorname{diam} D)^{n+1}}{V(K)^2} \leq \frac{L_n^{n+1}}{(1-x)^{n+3}} \leq L_n^{n+1} \exp\left(\frac{(n+3)x}{1-x}\right) \leq \exp(1)\, L_n^{n+1},$$

using $-\log(1-x) \leq x/(1-x)$ and $x/(1-x) \leq 1/(n+3)$. Then (9) gives $a_* \leq P_n\delta_A$. Since $n\omega_n \geq 2\omega_{n-1} \geq \omega_n$, we have $T_n \geq 1$ and $P_n \geq 1$, and Lemma 6.2 gives $m(D) = 1 - \delta_A + a_* \leq 1 + (P_n - 1)\delta_A \leq 1 + (P_n - 1)d\tau$. □

## 7. The convex hull is close to a ball

**Lemma 7.1.** Let $K$, $D$ and $r$ be as in Sections 3 to 5. Then

$$r^d\, \bar{h} \leq V(D), \qquad \bar{h} = \int_{\mathbb{S}^{n-1}} h_D\, d\sigma.$$

*Proof.* Translate $D$ and $K$ together so that $0 \in \operatorname{int} D$. Lemma 5.4 with $z = 0$ and $t = 0$, the inequality $x \cdot \nu \geq 0$ on $\partial D$ and the divergence theorem give

$$n\omega_n\, \bar{h} \leq r^{-d} \int_A x \cdot \nu\, d\mathcal{H}^{n-1} \leq r^{-d} \int_{\partial D} x \cdot \nu\, d\mathcal{H}^{n-1} = r^{-d}\, n\, |D|. \qquad \square$$

**Corollary 7.2.** In the setting of Section 6 with $(n+4)(2n+1)d\tau \leq 1$,

$$\frac{\bar{h}}{r} \leq (1+\tau)^n\, m(D)^{n/d} \leq \exp\left(nP_n\tau\right).$$

*Proof.* By Lemma 7.1 and Proposition 5.3 applied to the convex body $D$, $\bar{h} \leq r^{-d}V(D) \leq r^{-d}m(D)^{n/d}$, and $r^{-n} = (1+\tau)^n$. Corollary 6.6 gives $m(D)^{n/d} \leq \left(1 + (P_n - 1)d\tau\right)^{n/d} \leq \exp\left(n(P_n - 1)\tau\right)$, and $(1+\tau)^n \leq \exp(n\tau)$. □

The proof of Theorem 2 uses the mass of $\Theta$ through the following pointwise bound, whose constant is sharp. For $v \in L^1(\sigma)$ put

$$z_v = n \int_{\mathbb{S}^{n-1}} v(u)\, u \, d\sigma(u).$$

Since $\int u_i u_j \, d\sigma = \delta_{ij}/n$, the function $u \mapsto z_v \cdot u$ is the component of $v$ of degree one. For $v = h_D$ the point $z_v$ is the Steiner point of $D$. Recall from Section 6 that $b_n = T_n^d \geq 1$. In particular $b_2 = \pi/2$ and $b_3 = 2$.

**Lemma 7.3 (a sharp one-sided bound).** Let $v$ be continuous on $\mathbb{S}^{n-1}$, and assume that the distribution $(\Delta_{\mathbb{S}} + d)v$, defined as in Proposition 4.2, is nonnegative. Then, for every $u_0 \in \mathbb{S}^{n-1}$,

$$v(u_0) - z_v \cdot u_0 \leq b_n \int_{\mathbb{S}^{n-1}} v \, d\sigma. \tag{10}$$

Equality holds at $u_0$ for $v(u) = |u \cdot u_0|$, the restriction of the support function of the segment $[-u_0, u_0]$, and therefore for $v = h - \varrho$, where $h$ is the support function of $\varrho B^n + [-su_0, su_0]$ with $\varrho \geq 0$ and $s > 0$.

*Proof.* *Smoothing.* Let $\psi \geq 0$ be a smooth function on the rotation group with integral one, supported near the identity, and $v_\psi(u) = \int v(\mathsf{U}^{-1}u)\, \psi(\mathsf{U})\, d\mathsf{U}$. Since $\Delta_{\mathbb{S}}$ commutes with rotations, $v_\psi$ is smooth and $(\Delta_{\mathbb{S}} + d)v_\psi \geq 0$. As $\psi$ concentrates at the identity, $v_\psi \to v$ uniformly, and the three terms of (10) converge. So we may assume that $v$ is smooth.

*Parallels.* For $0 < t < 1$ let $g_+(t)$ and $g_-(t)$ be the means of $v$ over the parallels $\{u \cdot u_0 = t\}$ and $\{u \cdot u_0 = -t\}$ with respect to their invariant probability measures. For $n = 2$ each parallel consists of two points, with equal weights. Let $\mathcal{G}(\vartheta) = g_+(\cos\vartheta)$ for $0 < \vartheta < \pi/2$. Averaging over the orthogonal maps that fix $u_0$ commutes with $\Delta_{\mathbb{S}}$, and on functions of the angle $\vartheta$ to $u_0$ the operator $\Delta_{\mathbb{S}}$ acts as $\mathcal{G}'' + (d-1)\cot\vartheta\, \mathcal{G}'$. Hence $\mathcal{G}'' + (d-1)\cot\vartheta\, \mathcal{G}' + d\,\mathcal{G} \geq 0$, and multiplying by $\sin^{d-1}\vartheta \cos\vartheta > 0$ gives

$$\frac{d}{d\vartheta}\left[\sin^{d-1}\vartheta \left(\mathcal{G}'\cos\vartheta + \mathcal{G}\sin\vartheta\right)\right] \geq 0.$$

The bracket tends to $0$ as $\vartheta \downarrow 0$, for $d \geq 2$ because of the factor $\sin^{d-1}\vartheta$, and for $d = 1$ because $\mathcal{G}$ extends to an even smooth function of $\vartheta$. So $\mathcal{G}'\cos\vartheta + \mathcal{G}\sin\vartheta \geq 0$, that is $\mathcal{G}/\cos\vartheta$ does not decrease, and $g_+(t)/t$ does not increase on $(0, 1)$. The same holds for $g_-$, with $-u_0$ in place of $u_0$.

*Averages.* Let $\kappa$ be the image of $\sigma$ under $u \mapsto u \cdot u_0$, restricted to $(0, 1)$, and $m_i = \int_0^1 t^i \, d\kappa(t)$. Then $m_1 = \omega_{n-1}/(n\omega_n) = 1/(2b_n)$ and $m_2 = 1/(2n)$. Moreover $\int v \, d\sigma = \int_0^1 (g_+ + g_-)\, d\kappa$, and $z_v \cdot u_0 = n \int_0^1 t\,(g_+ - g_-)\, d\kappa$. Put $\ell_\pm = m_2^{-1} \int_0^1 t\, g_\pm \, d\kappa$, so that $\ell_+ - \ell_- = 2z_v \cdot u_0$. The number $\ell_+$ is the mean of $g_+(t)/t$ for the probability measure $t^2 d\kappa(t)/m_2$, and $g_+(t)/t \geq \lim_{s \to 1} g_+(s)/s = v(u_0)$, so $v(u_0) \leq \ell_+$. For the probability measure $t\, d\kappa(t)/m_1$, the function $t$ increases and $g_\pm(t)/t$ does not, so by Chebyshev's inequality the mean of their product is at most the product of their means. This gives $m_2 \ell_\pm/m_1 \leq (m_2/m_1)\, m_1^{-1} \int_0^1 g_\pm \, d\kappa$. Hence

$$v(u_0) - z_v \cdot u_0 \leq \ell_+ - \tfrac{1}{2}(\ell_+ - \ell_-) = \tfrac{1}{2}(\ell_+ + \ell_-) \leq \frac{1}{2m_1} \int_0^1 (g_+ + g_-)\, d\kappa = b_n \int v \, d\sigma.$$

*Equality.* The function $x \mapsto |x \cdot u_0|$ is convex, so by (6), as in the proof of Proposition 4.2, $(\Delta_{\mathbb{S}} + d)|u \cdot u_0| \geq 0$. For $v(u) = |u \cdot u_0|$ we have $z_v = 0$, $v(u_0) = 1$ and $\int v \, d\sigma = 2m_1$, so (10) is an equality. The support function of $\varrho B^n + [-su_0, su_0]$ is $\varrho + s|u \cdot u_0|$. □

For a compact convex set $C$ of positive dimension, Linhart [25] bounded its circumradius by $b_n \bar{h}_C$. Equality holds precisely for segments [5, Theorem 1.4(i)], since the first intrinsic volume is $2b_n \bar{h}_C$. In the plane this is the perimeter bound $P(C)/4$. Lemma 7.3 specifies the Steiner point as center. More importantly, in dimensions $n \geq 3$ the distributional hypothesis controls only the trace. We apply it to $h_D - r$, which need not be a support function.

There is also a potential-theoretic interpretation. Berg's inverse of the Christoffel operator on the complement of the first harmonics [2], [31, §8.3] has a zonal kernel. Normalize the inverse of $\Delta_{\mathbb{S}} + d$ relative to $\sigma$ and write its kernel as $g(t)$, $t = u \cdot u_0$. Away from the pole, removing the first harmonics gives $(1 - t^2)g'' - dtg' + dg = -nt$. Differentiating and using smoothness at $-1$ gives

$$(1 - t^2)^{(d+2)/2} g''(t) = -n \int_{-1}^{t} (1 - s^2)^{d/2} \, ds.$$

The limit used here, $(1 - t^2)^{(d+2)/2} g''(t) \to 0$ as $t \to -1$, is also the case $j = n$, $m = 2$ of [6, Lemma 4.3], since $g$ is $n\omega_n/d$ times the Berg function $g_n$ of [6] up to a linear function. The formula shows that $g'' < 0$ on $(-1, 1)$, so the tangent at zero majorizes $g$. For smooth $v$ the linear part integrates to zero against $(\Delta_{\mathbb{S}} + d)v \, d\sigma$, and the segment gives $d \, g(0) = b_n$ since its measure is supported on the equator. For the segment this evaluation follows by smoothing with rotations, since the equator stays away from the pole. The direct argument above needs only the distributional inequality.

**Proposition 7.4 (an enclosing ball).** In the setting of Section 6, let $z$ be the Steiner point of $D$, and put $H = \bar{h}/r$. Then

$$h_{D-z} \leq R := r\Big(1 + b_n(H - 1)\Big) \quad \text{on } \mathbb{S}^{n-1}.$$

If $(n + 4)(2n + 1)d\tau \leq 1$, then $R^n \leq r^n \exp\left(b_n n^2 P_n \tau\right)$.

*Proof.* Apply Lemma 7.3 to $v = h - r$. By Proposition 4.2 the hypothesis holds, $z_v = z$ since $\int u \, d\sigma = 0$, and $\int v \, d\sigma = \bar{h} - r$. Hence $h(u) - z \cdot u \leq r + b_n(\bar{h} - r) = R$. If $(n + 4)(2n + 1)d\tau \leq 1$, Corollary 7.2 gives $H \leq \exp(nP_n\tau)$, and since $b_n \geq 1$ and $1 + q(\exp x - 1) \leq \exp(qx)$ for $q \geq 1$ and $x \geq 0$, $R/r \leq \exp(b_n n P_n \tau)$. □

## 8. Proofs of Theorems 1 and 2

**Proposition 8.1 (the exponent is sharp).** Let $E_t = \operatorname{diag}(\exp t, \exp(-t), 1, \ldots, 1) \, B^n$. Then $e(E_t) = O(t^2)$ and $\alpha(E_t) \geq c \, |t|$ for small $|t|$.

*Proof.* The ellipsoid $E_t$ is convex with $|E_t| = \omega_n$, so by Lemma 2.1(3) its shadow deficit is $(\mathcal{H}^{n-1}(\partial E_t)/(n\omega_n))^{n/d} - 1$. This is a smooth even function of $t$ that vanishes at $t = 0$, hence $O(t^2)$. Let $|t| \leq 1$, so that $E_t \subset B(0, 3)$, and let $\bar{B}(z, 1)$ be a unit ball with $|E_t \triangle \bar{B}(z, 1)| = \vartheta \, \omega_n$. If $|z| > 4$ then $\vartheta = 2$. If $|z| \leq 4$, both sets lie in $\bar{B}(0, 5)$. Comparing first moments, $\int_{E_t} x \, dx = 0$ and $\int_{\bar{B}(z,1)} x \, dx = \omega_n z$, gives $|z| \leq 5\vartheta$. Comparing $\int (x_1^2 - x_2^2) \, dx$, which is $2\omega_n \sinh(2t)/(n + 2)$ on $E_t$ and $\omega_n(z_1^2 - z_2^2)$ on $\bar{B}(z, 1)$, gives

$$2 \, |\sinh 2t| \leq (n + 2)\Big(25\vartheta + 25\vartheta^2\Big),$$

so $|t| \leq C(\vartheta + \vartheta^2)$. Taking the infimum over $z$ gives $\alpha(E_t) \geq c|t|$ for small $|t|$. □

The next lemma recovers the square root from an enclosing ball.

**Lemma 8.2.** Let $\beta \geq 1$. Suppose that whenever $E$, $\tau$ and $\varepsilon$ are as in Section 6 with $\tau < 1/\beta$, the convex hull $D$ of the dilated selected set lies in a closed ball of radius $R$ with $(1 + \tau)R^n \leq 1 + \beta\tau$. Then every Borel set $E \subset \mathbb{R}^n$ with $0 < |E| < \infty$ satisfies $\alpha(E) \leq 2\sqrt{\beta} \, e(E)^{1/2}$.

*Proof.* Both sides are invariant under dilations and translations, so we may assume $V(E) = 1$. If $e = e(E) \geq 1/\beta$, including $e = \infty$, then $\alpha(E) \leq 2 \leq 2\sqrt{\beta e}$. Let $e < 1/\beta$, take $\varepsilon > 0$ with $e' = e + 2\varepsilon < 1/\beta$, and $\tau = \sqrt{e'/\beta}$. Then $\tau < 1/\beta$ and $e' = \beta\tau^2 < \tau$, so Section 6 applies. By Lemma 6.1, $1 - V(K_1) \leq e'/\tau = \beta\tau$. Let $\bar{B}(z, R)$ be the ball of the hypothesis. Then $K_1 = m(K_1)^{1/d} K \subset \bar{B}(z_1, R_1)$ with $z_1 = m(K_1)^{1/d} z$ and $R_1^n = W(K_1)R^n$. Compare $E$ with the ball $\bar{B}(z_1, 1)$, which has $V = 1 = V(E)$. Since $K_1 \subset E$ and $\bar{B}(z_1, 1)$ and $\bar{B}(z_1, R_1)$ are concentric,

$$V\Big(E \setminus \bar{B}(z_1, 1)\Big) \leq \Big(1 - V(K_1)\Big) + \Big[\Big(1 + e' - (1 + \tau)\Big(1 - V(K_1)\Big)\Big)R^n - 1\Big]_+,$$

by Lemma 6.1. Write $p = 1 - V(K_1)$ and $t = \beta\tau$, so $0 \leq p \leq t$ and $e' = t\tau$. The right side is convex in $p$. At zero it is at most $t$ since $e' < \tau$. At $p = t$ it equals $t$ since $(1 - t)R^n \leq (1 - t)(1 + t)/(1 + \tau) \leq 1$. Hence

$$\alpha(E) \leq \frac{|E \triangle \bar{B}(z_1, 1)|}{|E|} = 2V\Big(E \setminus \bar{B}(z_1, 1)\Big) \leq 2\beta\tau = 2\sqrt{\beta e'}.$$

Letting $\varepsilon \downarrow 0$ gives $\alpha(E) \le 2\sqrt{\beta e}$. □

*Proof of Theorem 2.* Let $b_n$ and $T_n$ be as in Section 6, $L_n$ and $P_n$ as in Corollary 6.6, and put

$$\beta_n = \frac{b_n n^2 P_n}{\log 2} = \frac{\exp(1)\, n^{n+5}\, b_n^{(n+1)/d}}{2(n+1)\log 2}, \qquad C_n = 2\sqrt{\beta_n}. \tag{11}$$

The second expression follows from $\omega_{n-1}/\omega_n = n/(2b_n)$ and $L_n = n\, b_n^{1/d}$. Since $b_n \ge 1$ and $2(n+1)\log 2\,(n+4)(2n+1)d \le \frac{45}{2}(\log 2)\, n^4 < 16n^4 \le \exp(1)\, n^{n+5}$ for $n \ge 2$, we have $\beta_n \ge (n+4)(2n+1)d$. If $\tau \le 1/\beta_n$, then $(n+4)(2n+1)d\tau \le 1$, and Proposition 7.4 gives a ball of radius $R$ containing $D$ with

$$(1+\tau)R^n \le (1+\tau)r^n \exp\left(b_n n^2 P_n \tau\right) \le \exp\left(b_n n^2 P_n \tau\right) \le 2^{\beta_n \tau} \le 1 + \beta_n \tau,$$

because $(1+\tau)r^n = (1+\tau)^{1-n} \le 1$ and $2^s \le 1+s$ for $0 \le s \le 1$. Lemma 8.2 gives (3) with $C_n = 2\sqrt{\beta_n}$. The optimality of the exponent is Proposition 8.1. □

*Proof of Theorem 1.* Suppose first that $e(E) = 0$. Then $\alpha(E) = 0$ by Theorem 2. Take balls $B_j$ with $|B_j| = |E|$ and $|E \triangle B_j| \to 0$. Then $|B_j \triangle B_k| \to 0$, which for balls of equal volume forces their centers to converge, and the limit ball $B'$ satisfies $|E \triangle B'| = 0$. By (4) the projection of $B'$ is contained up to a null set in that of $E$ in every direction. The means coincide, so the excess of the projection of $E$ is zero almost everywhere. Conversely, (2) and (4) give $|E| = |C|$ and equal projection measures almost everywhere, hence $e(E) = 0$. If $E$ is compact the relatively open null set $B' \setminus E$ is empty. □

Since $b_n \sim \sqrt{\pi n/2}$ by Stirling's formula, (11) gives $C_n \sim (2\exp(1)\sqrt{\pi/2}/\log 2)^{1/2}\, n^{n/2+9/4}$. The factor $n^{(n+1)/2}$ comes from raising the diameter bound in Proposition 6.4 to the power $n+1$ in (9). In dimensions two and three Appendix B avoids this power by estimating the measure of chords with two endpoints on the missing boundary.

## 9. The deficit profile

**Proposition 9.1 (global lower bounds).** For the profile defined before Theorem 3,

$$C_n^{\mathrm{opt}} = \sup_{0<s<2} \frac{s}{\sqrt{e_{n\min}(s)}} \ge \frac{1}{\sqrt{2^{1/(n-1)} - 1}} \ge \sqrt{n-1}.$$

In the plane $C_2^{\mathrm{opt}} > 4/3$.

*Proof.* The identity follows by taking the supremum of $s/\sqrt{e(E)}$ over pairs with $0 < s \le \alpha(E)$ in either order. Theorem 2 ensures positivity of the denominator. We always have $\alpha(E) < 2$ since a ball of volume $|E|$ centered at a density point has positive overlap with $E$.

Let $E$ be the union of $N \ge 2$ balls of radius $N^{-1/n}$ with pairwise center distances at least $2$. Then $V(E) = 1$. Translate the intersection of a unit test ball with each component by the negative of that component's center. The translated pieces lie in the same ball of volume $\omega_n/N$ and have disjoint interiors, since the translated test balls do. Thus the largest captured fraction is $1/N$, attained at a component center. Hence $\alpha(E) = 2(1 - 1/N)$. Subadditivity gives $m(E) \le N^{1/n}$, so

$$C_n^{\mathrm{opt}} \ge \frac{2(1 - 1/N)}{\sqrt{N^{1/d} - 1}}.$$

Taking $N = 2$ gives the first bound, and $2^{1/d} \le 1 + 1/d$ gives the second.

For two planar discs with center distance $2$, project onto a line making angle $\theta$ with the line of centers. The half-length of the projected union is $a_0 + \min(a_0, |\cos\theta|)$ with $a_0 = 1/\sqrt{2}$. Splitting the mean at $\pi/4$ gives

$$m_0 = \frac{3}{2\sqrt{2}} + \frac{2 - \sqrt{2}}{\pi} < \frac{5}{4}, \qquad C_2^{\mathrm{opt}} \ge \frac{1}{\sqrt{m_0^2 - 1}} > \frac{4}{3}.$$

Indeed $\pi > 25/8$ gives $m_0 < 16/25 + 43\sqrt{2}/100 < 5/4$. □

## Small deficit in the plane

For perimeter, Hall, Hayman and Weitsman [19] conjectured the sharp planar coefficient, and Hall and Hayman [18] obtained the convex case. Hall [17] conjectured the corresponding estimate for all measurable sets of finite positive area. Cicalese and Leonardi [7, Theorems 4.5 and 4.6] proved this extension. For planar convex bodies $e = 2\delta + \delta^2$, which accounts for the conversion of their coefficient $\pi/(8(4-\pi))$ into the coefficient in Theorem 3. For a general set of finite perimeter the comparison is one-sided, $e(E^{(1)}) \leq 2\delta(E) + \delta(E)^2$ by (13). Thus the shadow estimate implies the sharp leading perimeter bound. It also applies to sets of infinite perimeter.

We first prove an estimate with a remainder for convex bodies. To retain its coefficient for arbitrary Borel sets we will need $e(D) \leq e(K) + O(\tau^3)$ after selection. An error of order $\tau^2$ could change the leading term.

**Lemma 9.2 (convex estimate).** As $e(C) \downarrow 0$ for planar convex bodies, $\alpha(C) \leq L_{\mathrm{pl}}\sqrt{e(C)} + O(e(C))$.

*Proof.* Dilate a planar convex body $C$ so that $m(C) = 1$ and place its Steiner point at the origin. Write $h_C = 1 + \mathsf{u}$ on the circle and $v = V(C)$. The mean of $\mathsf{u}$ vanishes because $m(C) = \bar{h}_C$ by averaging widths. The first harmonics vanish by the choice of origin. The planar support function formula for area gives

$$\int_0^{2\pi} (\mathsf{u}'^2 - \mathsf{u}^2)\, d\theta = 2\pi(1 - v).$$

Indeed, for smooth support functions the area is $\frac{1}{2}\int h_C(h_C + h_C'')$, and circular convolution followed by addition of a small disc gives the identity by convergence in $H^1$ and in Hausdorff distance. Thus $\int \mathsf{u}^2 \leq 2\pi(1 - v)/3$ by Fourier expansion. The sharp inequality of Croce and Henrot [9, Theorem 1] applies to $2\pi$-periodic $H^1$ functions with zero mean and vanishing first harmonics. It gives

$$\left(\int |\mathsf{u}|\right)^2 \leq 2(4 - \pi)\int (\mathsf{u}'^2 - \mathsf{u}^2).$$

If $v$ is close to one, the origin is interior since $\|\mathsf{u}\|_{H^1} = O(\sqrt{1 - v})$. The radial function is bounded by $h_C$, so comparison with the concentric disc of radius $\sqrt{v}$ gives

$$\pi v\, \alpha(C) \leq \int (h_C^2 - v)_+ \leq 2\int \mathsf{u}_+ + \int \mathsf{u}^2 + 2\pi(1 - v) \leq \pi L_{\mathrm{pl}}\sqrt{1 - v} + O(1 - v).$$

Here $2\int \mathsf{u}_+ = \int |\mathsf{u}|$. Since $e(C) = v^{-1} - 1$, this proves the asserted upper bound for $C$. □

**Lemma 9.3 (lines missing the selected set).** Use the notation of Section 6 in the plane. Put $g = m(D) - 1$, $J = V(D \setminus K)$, $S = \mathcal{H}^1(M_*) = 2\pi a_*$ and let $\mathcal{N}$ consist of the oriented lines meeting $\operatorname{int} D$ and missing $K$. Then $\mu(\mathcal{N}) = g$. We have

$$g^2 \leq \frac{\pi^2 a_*^3}{8r^3} J. \tag{12}$$

*Proof.* For a chord of length $l$ in direction $w$ the rolling discs of radius $r$ at both endpoints give $|w \cdot \nu| \leq l/(2r)$ at each endpoint. Both endpoints of every chord in $\mathcal{N}$ belong to $M_*$. Lemma 6.3 with weight $1/l$ therefore gives

$$\int_{\mathcal{N}} l^{-1}\, d\mu \leq \frac{S^2}{16\pi r^2}.$$

For $x$ on an oriented chord let $t$ be the distance to its exit $y$. On the chord the integral of $t/l$ is $l/2$. For fixed $w$ write $x = q + sw$, $q \in w^\perp$. On each line $t = s_{\mathrm{exit}}(q) - s$, so $dq\, dt = dx$ by one-dimensional substitution and Fubini. Thus $d\mu\, dt = dw\, dx/(4\pi)$. Apply Fubini to $\mathbf{1}_{\mathcal{N}}(\ell(x, w))t/l$, where $\ell(x, w)$ is the oriented line through $x$ in direction $w$.

Only $x \in \operatorname{int} D \setminus K$ contribute. For each such $x$ enlarge the possible exits to all of $M_*$. The projection $y \mapsto w = (y - x)/|y - x|$ has Jacobian $|w \cdot \nu(y)|/t$. Multiplication by $t/l$ cancels the distance to the exit. The area formula therefore gives

$$\frac{1}{2}\int_{\mathcal{N}} l\, d\mu \leq \frac{1}{4\pi}\int_{(D \setminus K) \cap \operatorname{int} D} \int_{M_*} \frac{|w \cdot \nu(y)|}{l(x, w)}\, d\mathcal{H}^1(y)\, dx \leq \frac{|D \setminus K|S}{8\pi r},$$

where $l(x,w)$ is the full chord length. Thus $g^2 \le (\int_{\mathcal{N}} l^{-1}\,d\mu)(\int_{\mathcal{N}} l\,d\mu) \le S^3|D \setminus K|/(64\pi^2 r^3)$. Substituting $S = 2\pi a_*$ and $|D \setminus K| = \pi J$ gives (12). □

**Lemma 9.4 (transfer to the hull).** For $V(E) = 1$ and $0 < e = e(E)$ small set $\varepsilon = e^2$, $\tau = 4\sqrt{e}/L_{\mathrm{pl}}$ and $p = 1 - V(K_1)$. In the notation of Lemma 9.3,

$$e(D) \le e - \tau p + O(e^{3/2}), \qquad J = O(e).$$

*Proof.* Put $c_* = \pi^2 a_*^3/(8r^3) = O(\tau^3)$ by Corollary 6.6. With $v_K = V(K)$, another application of Cauchy-Schwarz gives

$$1 + e(D) = \frac{(1+g)^2}{v_K + J} \le \frac{(1+\sqrt{c_* J})^2}{v_K + J} \le v_K^{-1} + c_* = 1 + e(K) + c_*.$$

By Lemma 6.1, $p \le (e + 2e^2)/\tau = O(\sqrt{e})$. Thus $c_* = O(e^{3/2})$ and

$$e(K) = e(K_1) \le \frac{e + 2e^2 - \tau p}{1 - p}, \qquad e(D) \le e - \tau p + O(e^{3/2}).$$

We also need $J = O(e)$. Indeed $1 - v_K = e(K)/(1 + e(K)) = O(e)$ and $g \le a_* = O(\tau)$. By Proposition 5.3 and (12),

$$J \le (1+g)^2 - v_K \le 1 - v_K + \tfrac{1}{2}J + 2c_* + g^2.$$

Absorbing $J/2$ proves the claim. □

**Lemma 9.5 (nested sets).** For nested Lebesgue measurable sets $U \subset F$ of finite positive area, comparison with concentric discs of the two areas gives

$$\bigl|\,|F|\alpha(F) - |U|\alpha(U)\,\bigr| \le 2|F \setminus U|.$$

*Proof.* At any center the concentric discs $B_U \subset B_F$ of the prescribed areas satisfy

$$F \setminus B_F \subset (U \setminus B_U) \cup (F \setminus U), \qquad U \setminus B_U \subset (F \setminus B_F) \cup (B_F \setminus B_U).$$

Since $|B_F \setminus B_U| = |F \setminus U|$, taking infima in each direction and multiplying by two proves the claim. □

**Proposition 9.6 (the sharp planar limit).** Uniformly over planar Borel sets of finite positive area,

$$\alpha(E) \le L_{\mathrm{pl}}\sqrt{e(E)} + O(e(E)) \quad \text{as } e(E) \downarrow 0.$$

The leading constant is optimal. More precisely,

$$e2\mathrm{min}\,(s) = \frac{\pi}{4(4-\pi)}s^2 + O(s^3) \quad \text{as } s \downarrow 0.$$

*Proof.* Use Lemma 9.4 and apply Lemma 9.5 to $K_1 \subset E$ and $K \subset D$. Since $\alpha(K_1) = \alpha(K)$ and $V(D)/v_K = 1 + O(e)$ with $v_K = V(K)$, we lose at most $2p + O(e)$. By Lemma 9.2 and the concavity estimate $\sqrt{e(D)} \le \sqrt{e} + (e(D) - e)/(2\sqrt{e})$, the choice of $\tau$ cancels this loss to leading order. We obtain

$$\alpha(E) \le \alpha(D) + 2p + O(e) \le L_{\mathrm{pl}}\sqrt{e} + \left(2 - \frac{L_{\mathrm{pl}}\tau}{2\sqrt{e}}\right)p + O(e) = L_{\mathrm{pl}}\sqrt{e} + O(e).$$

*Sharpness.* Take $\mathsf{u}(\theta) = \cos\theta + \sin\theta - 1$ for $0 \le \theta \le \pi/2$ and extend by $\mathsf{u}(\theta + \pi/2) = -\mathsf{u}(\theta)$, as in [9]. Put $I = \int |\mathsf{u}| = 2(4 - \pi)$. Since $\mathsf{u}$ is $C^{1,1}$ with $\mathsf{u}'' + \mathsf{u} = -\operatorname{sign}\mathsf{u}$ almost everywhere, $1 + t\mathsf{u}$ is a support function for $0 < t < 1$. Its body $C_t$ is centrally symmetric and satisfies

$$m(C_t) = 1, \qquad V(C_t) = 1 - \frac{I}{2\pi}t^2, \qquad \alpha(C_t) = \frac{I}{\pi}t + O(t^2).$$

Indeed the boundary point with normal angle $\theta$ has polar angle $\theta + O(t)$ and length $1 + t\mathsf{u}(\theta) + O(t^2)$, uniformly. The equal-area disc has radius $1 + O(t^2)$. A best center exists by continuity of overlap and boundedness of $C_t$. It satisfies $z = O(t)$ by comparison of first moments with $C_t$, since the centered disc already gives asymmetry $O(t)$ and any competing disc must intersect $C_t$. The translated disc has radial function $1 + z \cdot w + O(t^2)$ in direction $w$. Pairing $w$ with $-w$ shows that $\int |t\mathsf{u} - z \cdot w|$ is minimized at zero. This proves the expansion.

Consequently $\alpha(C_t)/\sqrt{e(C_t)} \to L_{\mathrm{pl}}$. For the profile choose $t = \pi s/I + c_0 s^2$ with $c_0$ fixed sufficiently large. Indeed $|\alpha(C_t) - It/\pi| \le Ct^2$ with $C$ independent of $c_0$, and $t \le 2\pi s/I$ for sufficiently small $s$ at fixed $c_0$. Taking $Ic_0/\pi > 4C\pi^2/I^2$ gives $\alpha(C_t) \ge s$. This gives the upper bound with remainder $O(s^3)$. For the lower bound it suffices by this construction to consider $e = O(s^2)$, where $s \le L_{\mathrm{pl}}\sqrt{e} + O(e)$ gives $e \ge s^2/L_{\mathrm{pl}}^2 - O(s^3)$. □

The dimension enters in the estimate for missed chords. For $n = 3$ the endpoint bound from the rolling balls cancels the entire denominator of the kernel in Lemma 6.3. With $S = \mathcal{H}^2(M_*)$ it gives $\mu(\mathcal{N}) \le S^2/(4\pi^2 r^2)$. This is only $O(\tau^2)$, the order of the deficit itself. In dimensions $n \ge 4$ a singular factor $|y - x|^{3-n}$ remains. These estimates do not determine the leading coefficient there.

## Large asymmetry

**Proposition 9.7 (large asymmetry).** For $0 < s < 2$ set $q = 1 - s/2$. Then

$$1 + e_{n\min}(s) \sim q^{-1/(n-1)} \quad (s \uparrow 2,\ n \ge 3), \qquad \frac{\pi^2}{64q} \le 1 + e_{2\min}(s) \le \lceil q^{-1} \rceil.$$

The planar bounds hold on the entire interval $0 < s < 2$.

Appendix C proves the proposition. The upper bound comes from separated balls. For the lower bound one must control the overlap of shadows of widely separated pieces. The interaction of distant pairs contributes a term of order $R^{2-n}$ after normalization, where $R = q^{-1/n}$. In the plane this term need not disappear, as the following construction shows.

**Proposition 9.8 (overlap in the plane).** Let $\varphi_0 \in (0, \pi/2)$ satisfy $\sin^2 \varphi_0 = \pi\sqrt{3}/8$. Then

$$\limsup_{s \uparrow 2} q\Big(1 + e_{2\min}(s)\Big) \le \left[\frac{2}{\pi}(\varphi_0 + \sin\varphi_0 \cos\varphi_0)\right]^2 < 1.$$

Thus the leading constant in dimensions $n \ge 3$ fails in dimension two.

*Proof.* Put $N = \lceil q^{-1} \rceil$ and take the $N$ points nearest the origin in a triangular lattice of spacing $2\sqrt{N}$, breaking ties arbitrarily. Let $E_N$ be the union of the closed unit discs about them. As in Proposition 9.1, a test disc of radius $\sqrt{N}$ captures at most the area of one disc. Hence $V(E_N) = N$ and $\alpha(E_N) = 2(1 - 1/N) \ge s$.

Divide the center coordinates by $N$. The scaled lattice cells have area $2\sqrt{3}/N$ and diameter $\varsigma_N = O(N^{-1/2})$. Put $\kappa^2 = 2\sqrt{3}/\pi$ and let $R_N$ be the largest selected distance to the origin after scaling. The union of the $N$ centered cells has area $\pi\kappa^2$. Up to boundaries it contains the disc of radius $(R_N - \varsigma_N)_+$ and lies in the disc of radius $R_N + \varsigma_N$. Hence $R_N = \kappa + O(\varsigma_N)$. For any half-plane, the union of cells with centers in it differs from its intersection with the radius-$\kappa$ disc only in strips along the line and the circle of total area $O(\varsigma_N)$, uniformly in the line.

Fix a projection onto a line and use the original scale. Inside $[-Ns_*, Ns_*]$ the projected union has length at most $2Ns_*$. Outside this interval it has length at most twice the number of centers projecting beyond $Ns_* - 1$ in absolute value. The counting error for the two caps is uniform in the projection direction. Averaging gives, for $0 < s_* < \kappa$,

$$\limsup_{N \to \infty} \frac{m(E_N)}{N} \le s_* + \frac{2}{\sqrt{3}} \int_{s_*}^{\kappa} \sqrt{\kappa^2 - u^2}\, du.$$

The derivative vanishes at $s_* = \kappa\cos\varphi_0$. Substitution gives $2(\varphi_0 + \sin\varphi_0 \cos\varphi_0)/\pi$, strictly less than the value $1$ at $s_* = 0$. Now $1 + e(E_N) = m(E_N)^2/N$ and $qN \to 1$. □

*Proof of Theorem 3.* Proposition 9.6 gives the first assertion. Propositions 9.7 and 9.8 give the other two. □

**Corollary 9.9 (maximizing sequences).** There is $s_0 > 0$ such that every sequence of planar Borel sets with $0 < e(E_j) < \infty$ and $\alpha(E_j)/\sqrt{e(E_j)} \to C_2^{\mathrm{opt}}$ eventually satisfies

$$s_0 \le \alpha(E_j) \le 2 - \frac{\pi^2}{104}.$$

*Proof.* If no such $s_0$ existed, a diagonal choice would give a maximizing sequence with $\alpha(E_j) \to 0$. Since $C_2^{\mathrm{opt}} > 4/3$, this forces $e(E_j) \to 0$, and Proposition 9.6 gives $C_2^{\mathrm{opt}} \le L_{\mathrm{pl}} < 4/3$ since $\pi > 3$, a contradiction. At the other endpoint, a quotient above $4/3$ gives $e(E_j) < 9/4$. Since $e(E_j) \ge e2\mathrm{min}(\alpha(E_j))$, Proposition 9.7 gives $1 - \alpha(E_j)/2 \ge \pi^2/(64(1 + e(E_j)))$. □

## 10. Sets of finite perimeter

Let $E$ be a set of finite perimeter $P(E)$ with $0 < |E| < \infty$, and let $E^{(1)}$ be the set of its points of density one. It is a Borel set, and $|E \triangle E^{(1)}| = 0$ by the Lebesgue density theorem, so $\alpha(E) = \alpha(E^{(1)})$ and $V(E^{(1)}) = V(E)$. The mean shadow depends on the representative, while the perimeter does not, and $E^{(1)}$ is the representative for which the two can be compared.

**Lemma 10.1.** $m(E^{(1)}) \le P(E)/(n\omega_n)$.

*Proof.* Let $\chi$ be a smooth probability density supported in the unit ball, $\chi_j(x) = j^n \chi(jx)$, and $g_j = 1_E * \chi_j$. Each $g_j$ is smooth and tends to $0$ at infinity, since $1_E \in L^1$. Fix $u \in \mathbb{S}^{n-1}$ and $y \in \pi_u E^{(1)}$, and choose $x_1 = y + t_0 u \in E^{(1)}$. Then $|1 - g_j(x_1)| \le \|\chi\|_\infty j^n |B(x_1, 1/j) \setminus E| \to 0$. On the line $y + \mathbb{R}u$ the function $g_j$ rises from $0$ to $g_j(x_1)$ and returns to $0$, so

$$2 \cdot 1_{\pi_u E^{(1)}}(y) \le \liminf_{j \to \infty} \int_{\mathbb{R}} \left| \partial_u g_j(y + tu) \right| dt.$$

The set $\pi_u E^{(1)}$ is analytic, hence Lebesgue measurable [3, §1.10]. Integrating over $y \in u^\perp$, by Fatou's lemma, since $\partial_u g_j = (D_u 1_E) * \chi_j$ and convolution with $\chi_j$ does not increase the total variation,

$$2\,\mathcal{H}^{n-1}(\pi_u E^{(1)}) \le |D_u 1_E|(\mathbb{R}^n) = \int_{\mathbb{R}^n} |\nu_E \cdot u| \, d|D1_E|,$$

where $D1_E = -\nu_E |D1_E|$, with $|\nu_E| = 1$ almost everywhere with respect to $|D1_E|$, is the polar decomposition of the vector measure $D1_E$ [10, §5.1], and $|D1_E|(\mathbb{R}^n) = P(E)$. Average over $u$ with respect to $\sigma$ and use $\int |\nu_E(x) \cdot u| \, d\sigma(u) = 2\omega_{n-1}/(n\omega_n)$. No structure theorem for the reduced boundary is needed. □

**Multiplicity.** The comparison $\mathrm{shad}\, K \le \omega_{n-1} \mathcal{H}^{n-1}(\partial K)/(n\omega_n)$ stated for compact sets in [21, §1] requires a qualification. A flat $(n-1)$-disc is its own topological boundary and its mean shadow is twice this bound, by the area formula. For a countably rectifiable boundary of finite area the comparison holds if almost every hitting line meets the boundary at least twice. Lemma 10.1 obtains the factor two from variation along a line. This point does not affect the mean shadow inequality of [21].

*Proof of Corollary 4.* A ball $B_E$ with $|B_E| = |E|$ has $P(B_E)/(n\omega_n) = V(E)^{d/n}$, so Lemma 10.1 gives

$$e(E^{(1)}) \le \left(1 + \delta(E)\right)^{n/d} - 1. \tag{13}$$

Since $e(E^{(1)}) \ge 0$ by Proposition 5.3, this gives $\delta(E) \ge 0$. If $\delta(E) \le 1$, the convexity of $t \mapsto (1 + t)^{n/d}$ gives $e(E^{(1)}) \le (2^{n/d} - 1)\,\delta(E) \le 3\,\delta(E)$, and Theorem 2 applied to the Borel set $E^{(1)}$ gives $\alpha(E) = \alpha(E^{(1)}) \le \sqrt{3}\, C_n \sqrt{\delta(E)}$. If $\delta(E) > 1$, then $\alpha(E) \le 2 < 2\sqrt{\delta(E)}$. So Corollary 4 holds with $C_n' = \max(\sqrt{3}\, C_n, 2)$. □

**Remark 10.2.** Proposition 5.3 and (13) give the isoperimetric inequality, and Theorem 1 gives its equality case. The application of Proposition 5.3 to $D$ in Corollary 7.2 uses the convex case already proved in Section 5.

**Remark 10.3 (failure of a reverse deficit bound).** In every dimension let $E_w = B^n \setminus \{|x_1| < w/2\}$ for $0 < w < 1$. Then $W(E_w) \le 1$ and $V(E_w) = 1 - O(w)$, so $e(E_w) = O(w)$. The spherical zone removed has area tending to zero, while each of the two new flat faces has area $\omega_{n-1}(1 - w^2/4)^{(n-1)/2}$. Thus

$$\delta(E_w) \longrightarrow \frac{2\omega_{n-1}}{n\omega_n},$$

which is $1/2$ for $n = 3$. Theorem 2 gives $\alpha(E_w) = O(\sqrt{w})$, whereas the bound from Corollary 4 stays away from zero. No comparison $\delta \le \Upsilon(e)$ with $\Upsilon(e) \to 0$ can reverse the deduction of Corollary 4.

## 11. Weighted mean shadows

Let $f$ be a positive continuous even function on $\mathbb{S}^{n-1}$, and for a Borel set $E$ put

$$\operatorname{shad}_f E = \int_{\mathbb{S}^{n-1}} \mathcal{H}^{n-1}(\pi_w E)\, f(w)\, d\sigma(w).$$

The integrand is measurable for the completion of $\sigma$, by Fubini's theorem applied to the analytic set of lines in the proof of Lemma 2.1(1). Since $\pi_{-w} = \pi_w$, only the even part of a weight matters, so the assumption that $f$ is even is no restriction. Put

$$\varphi(x) = \frac{1}{2} \int_{\mathbb{S}^{n-1}} |x \cdot w|\, f(w)\, d\sigma(w), \qquad x \in \mathbb{R}^n.$$

This is a norm. Let $Z = Z_f$ be the convex body with $h_Z = \varphi$. It is a zonoid. For a convex body $K$, the area formula gives $\mathcal{H}^{n-1}(\pi_w K) = \frac{1}{2} \int_{\partial K} |\nu \cdot w|\, d\mathcal{H}^{n-1}$, and therefore

$$\operatorname{shad}_f K = \int_{\partial K} \varphi(\nu)\, d\mathcal{H}^{n-1} = n\, \mathsf{V}(K[n-1], Z), \tag{14}$$

where $\mathsf{V}$ is the mixed volume [31, §5.1].

*The curvature of* $Z$. For $w \in \mathbb{S}^{n-1}$ and $\psi \in C_c^\infty(\mathbb{R}^n \setminus \{0\})$, $\int |x \cdot w|\, \partial_i \partial_j \psi\, dx = 2 w_i w_j \int_{w^\perp} \psi\, d\mathcal{H}^{n-1}$. Integrating against $f(w)\, d\sigma(w)$, writing $x = \rho v$ in each $w^\perp$, and exchanging the order of the pairs $(v, w)$ of orthogonal unit vectors as in Appendix A gives

$$\langle \partial_i \partial_j \varphi, \psi \rangle = \int_{\mathbb{R}^n} \psi(x)\, |x|^{-1} \hat{M}_{ij}(x/|x|)\, dx, \tag{15}$$

where

$$\hat{M}(v) = \frac{1}{n\omega_n} \int_{\mathbb{S}^{n-1} \cap v^\perp} w \otimes w\, f(w)\, d\mathcal{H}^{n-2}(w).$$

Since $f$ is continuous, $\hat{M}$ is continuous, so $\varphi \in C^2(\mathbb{R}^n \setminus \{0\})$, and for a unit vector $u$ the restriction of $\nabla^2 \varphi(u)$ to $u^\perp$ is $M(u) = \hat{M}(u)|_{u^\perp}$. Since $\int_{\mathbb{S}^{n-1} \cap u^\perp} w \otimes w\, d\mathcal{H}^{n-2} = \omega_{n-1} I$ on $u^\perp$, we have $M(u) \geq \lambda_0 I$ with $\lambda_0 = \omega_{n-1} \min f / (n\omega_n) > 0$. In particular $\varphi - \lambda_0 |\cdot|$ is convex by the argument of Proposition 4.1(2), so $Z$ has an inner rolling ball and a unique normal at every boundary point. Differentiability of $\varphi$ gives a unique supporting point in each direction. Thus the inverse Gauss map $\nabla\varphi : \mathbb{S}^{n-1} \to \partial Z$ is a $C^1$ bijection with Jacobian $\det M$, $M(u)$ is the matrix of radii of curvature of $Z$ at the point with outer normal $u$, and the divergence theorem gives

$$n\, |Z| = \int_{\partial Z} x \cdot \nu\, d\mathcal{H}^{n-1} = \int_{\mathbb{S}^{n-1}} \varphi \det M\, du. \tag{16}$$

For $f \equiv 1$, $Z$ is the ball of radius $\omega_{n-1}/(n\omega_n)$. We normalize

$$V_f(E) = \frac{|E|}{|Z|}, \qquad m_f(E) = \frac{\operatorname{shad}_f E}{n|Z|}, \qquad W_f(E) = m_f(E)^{n/d}.$$

By (14) and (16), $V_f = W_f$ for the homothets of $Z$.

In this notation Theorem 5 states that every Borel set $E$ satisfies

$$\operatorname{shad}_f E \ \geq\ n\, |Z_f|^{1/n}\, |E|^{(n-1)/n}, \tag{17}$$

or $V_f(E) \leq W_f(E)$. We prove the equality statement of Theorem 5 for positive continuous weights. For the application to Petty's inequality we also need the following extension of the inequality.

**Proposition 11.1 (directional measures).** Let $\gamma$ be a finite even Borel measure on the sphere, not supported on a great subsphere. Then

$$\int \mathcal{H}^{n-1}(\pi_w E)\, d\gamma(w) \geq n |Z_\gamma|^{1/n} |E|^{d/n}, \qquad h_{Z_\gamma}(x) = \frac{1}{2} \int |x \cdot w|\, d\gamma(w).$$

In particular (17) holds for even $f \geq 0$ in $L^1(\sigma)$ with positive integral. We set $0 \cdot \infty = 0$ in the weighted integrand.

*Proof.* We deduce this from the positive continuous case of (17), proved independently below. The support function is strictly positive on the sphere by the hypothesis on $\gamma$. Approximate $\gamma$ weakly by positive continuous even densities against $\sigma$, using rotation smoothing and adding $1/i$ to the $i$th density. The support functions converge uniformly by equicontinuity, so the volumes converge. For compact $K$, $w \mapsto \mathcal{H}^{n-1}(\pi_w K)$ is bounded and upper semicontinuous. In local orthonormal frames the images vary continuously in Hausdorff distance, and volume is upper semicontinuous on compact sets. The integral against $\gamma$ therefore dominates the upper limit of the approximating integrals. For Borel $E$ the measurability argument of Lemma 2.1 applies with the completion of $\gamma$. Take compact subsets approximating $|E|$ from below and use monotonicity. For $d\gamma = f\,d\sigma$ take a Borel representative. Every great subsphere is $\sigma$-null, so a nonzero density meets the spanning hypothesis. □

For mass $t_i/2$ at each of $\pm e_i$, $t_i > 0$, the zonoid is the box with side lengths $t_i$. Writing $A_i = \mathcal{H}^{n-1}(\pi_{e_i} E)$ gives

$$\sum_i t_i A_i \geq n \left( \prod_i t_i \right)^{1/n} |E|^{d/n}.$$

Taking $t_i = 1/A_i$ gives the Loomis-Whitney inequality $|E|^d \leq \prod_i A_i$ [26] when the areas are finite and positive. A zero area forces $|E| = 0$ by Fubini, and an infinite area with all others positive is immediate. With $t_i = 1$ equality holds for $E = U^n$ with $U$ a union of two disjoint intervals of positive length separated by a gap. Thus rigidity can fail for atomic measures.

*Proof of the inequality in Theorem 5.* By inner approximation it suffices to consider compact sets. We give the changes to Sections 3 to 5.

*Lines.* Let $\lambda_f$ be the measure $f(u)\,du$ times Lebesgue measure on $u^\perp$ on the oriented lines $(u, q)$, and $\mu_f = \lambda_f/(n\omega_n\, n|Z|)$. Then $\mu_f\{\ell : \ell \cap L \neq \emptyset\} = m_f(L)$ for every Borel set $L$, as in Lemma 2.1(1). For a convex body $D$ and a Borel set $Y \subset \partial D$, the area formula for $\pi_u|_Y$ and $\int |\nu \cdot u|\, f(u)\, d\sigma(u) = 2\varphi(\nu)$ give

$$\int \#(Y \cap \ell)\, d\mu_f(\ell) = \frac{2}{n|Z|} \int_Y \varphi(\nu)\, d\mathcal{H}^{n-1}. \tag{18}$$

Since $f$ is bounded, $\mu_f$ is absolutely continuous with respect to $\mu$, so the null sets of Lemma 2.1(4) are $\mu_f$-null.

*Selection.* For $b > 0$ put $\Phi_b^f = bV_f - W_f$. Lemma 3.1 holds for $\Phi_b^f$, with the same proof, which uses only the regularity of Lebesgue measure, the monotonicity of $\operatorname{shad}_f$ under inclusion, and the fact that a set of positive volume has projections of positive measure.

**Lemma 11.2 (cutting with a weight).** In the setting of Lemma 3.2, let $u_0$ be the outer normal and $\mathrm{II}$ the second fundamental form of $\partial C$ at $p$, and put $H_\varphi = \operatorname{tr}\left(M(u_0)\,\mathrm{II}\right)$. Then, as $t \downarrow 0$,

$$V_f(K) - V_f(K_t) \leq (1 + o(1))\, \frac{n}{H_\varphi} \left( m_f(K) - m_f(K_t) \right).$$

*Proof.* We use the notation of Appendix A. The normal coordinates, (24) and (25) do not involve $f$. Multiplying (25) by $f(w)/(n\omega_n)$, integrating over $w$ and exchanging the order of the orthogonal pairs, as for (26), gives

$$\operatorname{shad}_f K - \operatorname{shad}_f K_t \geq \frac{1}{n\omega_n} \int_{N'} \int_0^t \varkappa(u, s)\, \mathcal{B}(u, s)\, ds\, du,$$

where

$$\mathcal{B}(u, s) = \int_{\mathbb{S}^{n-1} \cap u^\perp} J_w(u, s)\, f(w)\, dw.$$

At $(u_0, 0)$, Cramer's rule gives $J_w = \det R(u_0) \left( R(u_0)^{-1} w \cdot w \right) = (\mathrm{II}\, w \cdot w)/G$, since $R(u_0)^{-1} = \mathrm{II}$ and $\det R(u_0) = 1/G$. By (15), $\mathcal{B}(u_0, 0) = G^{-1} \operatorname{tr}\left( \mathrm{II} \int w \otimes w\, f(w)\, dw \right) = n\omega_n H_\varphi/G$. The function $\mathcal{B}$ is continuous at $(u_0, 0)$. Indeed, for $u$ near $u_0$ let $\mathsf{U}_u$ be the rotation in the plane of $u_0$ and $u$ that maps $u_0$ to $u$. Then $\mathcal{B}(u, s) = \int_{\mathbb{S}^{n-1} \cap u_0^\perp} J_{\mathsf{U}_u w'}(u, s)\, f(\mathsf{U}_u w')\, dw'$, and the integrand is jointly continuous, because $R$ is continuous on $N$ and $f$ is continuous. Since the support of $\varkappa$ shrinks to $(u_0, 0)$, we get $\operatorname{shad}_f K - \operatorname{shad}_f K_t \geq (1 + o(1))\, H_\varphi\, \mathcal{I}(t)/G$, while $|K| - |K_t| = (1 + o(1))\, \mathcal{I}(t)/G$ by (24). Dividing by $n|Z|$ and by $|Z|$ gives the lemma, since $H_\varphi > 0$. □

From now on until the end of the proof, $K$ is a set given by Lemma 3.1 for $\Phi_b^f$, $D = \operatorname{Conv} K$, $A = K \cap \partial D$ and $r = m_f(K)^{1/d}/b$.

**Lemma 11.3.** Let $C \supset K$ be a convex body with $\partial C \cap K = \{p\}$, whose boundary is $C^2$ near $p$ with positive definite second fundamental form $\mathrm{II}$, and let $u_0$ be the outer normal at $p$. Then $\operatorname{tr}\left(M(u_0)\,\mathrm{II}\right) \leq d/r$.

*Proof.* The proof of Lemma 3.4 applies, with $V_f$, $m_f$, $W_f$ and Lemma 11.2 in place of $V$, $m$, $W$ and Lemma 3.2. □

**Proposition 11.4.** Let $Q(u)$ be as in Section 4.

1. For almost every $u \in \mathbb{S}^{n-1}$, $Q(u) \geq \frac{r}{d} M(u)$ and $\operatorname{tr}\left(M(u)^{-1}Q(u)\right) \geq d\,r$.
2. $D = D_0 + \frac{r}{d}Z$ for a compact convex set $D_0$, and $D = D_1 + \frac{r\lambda_0}{d}B^n$ for a compact convex set $D_1$. In particular the outer normal is defined everywhere on $\partial D$, and it is $d/(r\lambda_0)$-Lipschitz.
3. At $\mathcal{H}^{n-1}$-almost every point $x$ of $A$, the Jacobian $G$ of the Gauss map satisfies $G(x) \det M(\nu(x)) \leq r^{-d}$.

*Proof.* (1) In the proof of Proposition 4.1(1), Lemmas 3.3 and 11.3 give $\operatorname{tr}\left(M(u)(Q + \gamma I)^{-1}\right) \leq d/r$ for every $\gamma > 0$, where $M = M(u)$ and $Q = Q(u)$. The matrix $\Psi_\gamma = M^{1/2}(Q + \gamma I)^{-1}M^{1/2}$ is positive definite with trace at most $d/r$, so $\Psi_\gamma \leq \frac{d}{r}I$, that is $Q + \gamma I \geq \frac{r}{d}M$. By the inequality between the arithmetic and the harmonic mean of its eigenvalues, $\operatorname{tr}\left(M^{-1}(Q + \gamma I)\right) = \operatorname{tr}\Psi_\gamma^{-1} \geq d^2/\operatorname{tr}\Psi_\gamma \geq dr$. Let $\gamma \to 0$.

(2) By homogeneity, item 1 gives $\nabla^2 h \geq \frac{r}{d}\nabla^2\varphi$ pointwise almost everywhere on $\mathbb{R}^n \setminus \{0\}$. The distributional Hessian of $h$ is a nonnegative matrix-valued measure whose absolutely continuous part is the pointwise Hessian, and $\nabla^2\varphi$ is continuous. So $\nabla^2(h - \frac{r}{d}\varphi) \geq 0$ in the sense of distributions on $\mathbb{R}^n \setminus \{0\}$, and as in Proposition 4.1(2), $h - \frac{r}{d}\varphi$ is the support function of a compact convex set $D_0$. Since $Q \geq \frac{r}{d}M \geq \frac{r\lambda_0}{d}I$, Proposition 4.1(2), with $r\lambda_0$ in place of $r$, gives the second decomposition and the Lipschitz bound.

(3) The proof of Proposition 5.1, with Lemma 11.3 in place of Lemma 3.4, gives $\operatorname{tr}\left(M(\nu(x))S_x\right) \leq d/r$ at almost every point $x \in A$ with $G(x) > 0$. The inequality of the arithmetic and geometric means for the eigenvalues of $M^{1/2}S_xM^{1/2}$, which are nonnegative, gives $G(x)\det M(\nu(x)) \leq r^{-d}$. If $G(x) = 0$ there is nothing to prove. □

*Conclusion of the inequality.* Let $K_0$ be compact with $V_f(K_0) > 0$, and suppose that $W_f(K_0) < V_f(K_0)$. Choose $b$ with $W_f(K_0)/V_f(K_0) < b < 1$, so that $\Phi_b^f(K_0) > 0$, and let $K$ be given by Lemma 3.1. As in the proof of Proposition 5.1, for almost every $u$ the set $\nu^{-1}(u)$ is a single exposed point of $D$, hence a point of $A$. The Gauss map is Lipschitz, so the area formula, (16) and Proposition 11.4(3) give

$$n|Z| = \int_{\mathbb{S}^{n-1}} \varphi \det M \, du \leq \int_A \varphi(\nu)\, G \det M(\nu)\, dS \leq r^{-d} \int_A \varphi(\nu)\, dS = r^{-d}\, n|Z|\, a_f,$$

where $a_f = \int_A \varphi(\nu)\, d\mathcal{H}^{n-1}/(n|Z|)$. By (18), $\int \#(A \cap \ell)\, d\mu_f = 2a_f$. Lines that miss $K$ contribute nothing, and $\mu_f$-almost every line that meets $K$ meets $\partial D$ in at most two points. Thus $2a_f \leq 2m_f(K)$, and $r^d \leq a_f \leq m_f(K)$. Since $r^d = m_f(K)\, b^{-d}$ and $m_f(K) > 0$, this forces $b \geq 1$, a contradiction. Equations (14) and (16) give equality for homothets of $Z$. □

**Lemma 11.5 (loss under convexification).** Fix $f$ as in Theorem 5. There are $\tau_0 \in (0, 1]$ and $C$, depending only on $n$ and $f$, with the following property. Let $E$ be a Borel set with $V_f(E) = 1$ and $e_f := W_f(E) - 1 < \infty$, let $\varepsilon > 0$ and $0 < \tau \leq \tau_0$, and suppose that $e' := e_f + 2\varepsilon \leq \tau/2$. Then there is a compact set $K \subset E$, given by Lemma 3.1 for $\Phi_b^f$ with $b = 1 + \tau$, whose convex hull $D$ satisfies $\operatorname{diam} D \leq C$ and

$$1 - V_f(K) \leq e'/\tau, \qquad W_f(K) \leq 1 + e', \qquad m_f(K) \leq m_f(D) \leq m_f(K) + C\tau.$$

Until the end of this section constants may also depend on $f$.

*Proof.* Take $K_0 \subset E$ compact with $V_f(K_0) \geq 1 - \varepsilon$ and apply the weighted selection with $b = 1 + \tau$. As in Lemma 6.1, $\tau V_f(K) \geq \Phi_b^f(K) \geq \tau - e'$. Thus

$$\frac{1}{2} \leq 1 - e'/\tau \leq V_f(K) \leq 1, \qquad 0 \leq W_f(K) - V_f(K) \leq e'.$$

In particular $r = m_f(K)^{1/d}/b$ is bounded below by a positive constant. We do not rescale $K$. Put $D = \operatorname{Conv} K$, $A = K \cap \partial D$ and $M_* = \partial D \setminus A$. Lemma 11.3, Proposition 11.4 and the estimate $r^d \leq a_f \leq m_f(K)$ from the conclusion of the inequality hold for every $b > 0$, since their proofs use only that $K$ is given by Lemma 3.1 for $\Phi_b^f$. So they apply to this $K$. With $r^d = m_f(K)\,b^{-d}$ this gives

$$0 \le m_f(K) - a_f \le m_f(K)(1 - b^{-d}) = O_{n,f}(\tau).$$

For the next estimates $a = \mathcal{H}^{n-1}(A)/(n\omega_n)$ and $a_* = \mathcal{H}^{n-1}(\partial D \setminus A)/(n\omega_n)$ refer to this unscaled hull. By (18) and reversal of oriented lines, $m_f(K) - a_f$ is the $\mu_f$-measure of lines hitting $K$ that enter $D$ outside $A$. Since $f$ has a positive minimum and a finite maximum, $\mu_f$ and $\mu$ are comparable. Hence $m(K) = O_{n,f}(1)$ and $\delta_K := m(K) - a = O_{n,f}(\tau)$.

For $z \in D$ take $I_z$ as in Proposition 6.4, using the unweighted line measure. By Proposition 11.4(2) the boundary $\partial D$ is of class $C^1$, which is all that (7) and Lemma 6.3 require. Proposition 11.4(3) and the area formula give the lower bound below. Lines with exactly one endpoint in $A$ have measure at most $2\delta_K$ by reversal. On the lines with both endpoints in $A$ we use the chord moment estimate of Proposition 6.4. The remaining lines contribute zero. With $L = \operatorname{diam} D$ and $\bar{h}_D = \int h_D \, d\sigma$, we obtain

$$\frac{\omega_n}{\omega_{n-1}} r^d (\min \det M) \bar{h}_D \le I_z \le T_n a^{1+1/d} + 2\delta_K L.$$

Since $\bar{h}_D \ge L\omega_{n-1}/(n\omega_n)$ and $\min \det M > 0$, we can absorb $2\delta_K L$ into the lower bound for small $\tau$. This bounds $L$ uniformly. The proof of (9) without the normalization $m(K) = 1$ gives

$$a_* \le \frac{n\omega_{n-1}}{(n+1)\omega_n} \frac{L^{n+1} m(K)}{V(K)^2} \, \delta_K.$$

Indeed the slab estimate acquires the factor $m(K)$, and lines entering through $M_*$ and hitting $K$ have measure $\delta_K$. Since $V(K)$ stays bounded below, $\mathcal{H}^{n-1}(M_*) = O_{n,f}(\tau)$.

Up to a $\mu$-null family, every line meeting $D$ but missing $K$ has both endpoints in $M_*$. By (18) with $Y = M_*$, these lines have $\mu_f$-measure at most

$$\frac{1}{n|Z|} \int_{M_*} \varphi(\nu) \, d\mathcal{H}^{n-1} = O_{n,f}(\tau),$$

which proves the last claim. □

*Equality in Theorem 5.* Suppose equality holds with $V_f(E) = 1$. In Lemma 11.5 take $\varepsilon = \tau^2$ and let $\tau \downarrow 0$. Since $V_f(K) \le V_f(D) \le W_f(D)$, both $V_f(D)$ and $m_f(D)$ tend to one. As $K \subset E \cap D$, we have $|E \triangle D| \to 0$.

Fix a compact $E_0 \subset E$ of positive volume. Once $V_f(K) > 1 - V_f(E_0)$, the sets $K$ and $E_0$ meet. The diameter bound of Lemma 11.5 therefore puts all these hulls in a common ball. Along a sequence $\tau \downarrow 0$, Blaschke selection gives a Hausdorff limit $D_\infty$. Continuity of volume and of projection volumes for convex compact sets gives $V_f(D_\infty) = m_f(D_\infty) = 1$, by dominated convergence in the latter identity. Hausdorff convergence to a convex body implies convergence in symmetric difference, so $|E \triangle D_\infty| = 0$. By (14) and the equality case of Minkowski's first inequality [31, §7.2], $D_\infty$ is a translate of $Z_f$. Since $f$ is strictly positive and the two weighted shadows agree, (4) gives (2). Conversely, (2) and (4) give equality. If $E$ is compact, it contains $D_\infty$ since $D_\infty \setminus E$ is relatively open in $D_\infty$ and null. □

*The linearized operator.* Lemma 7.3 has an analogue for $Z$. For a function $w$ on the sphere let $\hat{w}(x) = |x| \, w(x/|x|)$, and let $Q[w](u)$ be the restriction of $\nabla^2 \hat{w}(u)$ to $u^\perp$. Thus $Q[\varphi] = M$, and $Q[h_D]$ is the matrix $Q$ of Section 4. Put

$$\mathcal{L}w = \det M \operatorname{tr}\left(M^{-1} Q[w]\right).$$

Then $\mathcal{L}\varphi = d \det M$, and $\mathcal{L}$ vanishes on linear functions. For $f \equiv 1$ it is a positive multiple of $\Delta_{\mathbb{S}} + d$. For $x \ne 0$ and $u = x/|x|$ let $\mathsf{P}(x)$ be the matrix that equals $\det M(u) \, M(u)^{-1}$ on $u^\perp$ and satisfies $\mathsf{P}(x)u = u$. It is positive definite and continuous in $x$. Since $\nabla^2 \hat{w}(x)x = 0$, homogeneity gives

$$\operatorname{tr}\left(\mathsf{P}(x) \nabla^2 \hat{w}(x)\right) = |x|^{-1} (\mathcal{L}w)(x/|x|). \tag{19}$$

For $w_1, w_2 \in C^2(\mathbb{S}^{n-1})$ and small $t_1, t_2$ the function $\varphi + t_1 w_1 + t_2 w_2$ is the support function of a convex body $Z_{t_1,t_2}$, since $M \ge \lambda_0 I$ and the matrices $Q[w_i]$ are bounded. As for (16), its volume is

$$|Z_{t_1,t_2}| = \frac{1}{n} \int_{\mathbb{S}^{n-1}} (\varphi + t_1 w_1 + t_2 w_2) \det\left(M + t_1 Q[w_1] + t_2 Q[w_2]\right) \, du,$$

and by the first variation of volume [31, §5.1]

$$\frac{\partial}{\partial t_i}|Z_{t_1,t_2}| = \int_{\mathbb{S}^{n-1}} w_i \det\Big(M + t_1 Q[w_1] + t_2 Q[w_2]\Big)\, du.$$

The two mixed second derivatives at zero agree, so

$$\int_{\mathbb{S}^{n-1}} w_1\, \mathcal{L}w_2\, du = \int_{\mathbb{S}^{n-1}} w_2\, \mathcal{L}w_1\, du. \tag{20}$$

Now take $w_1 = w$ and $t_2 = 0$, and put $\mathsf{B} = M^{-1/2}Q[w]M^{-1/2}$. The coefficient of $t^2$ in $\det(M + tQ[w])$ is $\frac{1}{2}\det M\,\big((\operatorname{tr}\mathsf{B})^2 - |\mathsf{B}|^2\big)$, where $|\mathsf{B}|^2 = \operatorname{tr}\mathsf{B}^2$. Comparing the coefficients of $t$ in the two expressions for the derivative of the volume gives

$$\int_{\mathbb{S}^{n-1}} \varphi \det M\,\Big((\operatorname{tr}\mathsf{B})^2 - |\mathsf{B}|^2\Big)\, du = (d-1)\int_{\mathbb{S}^{n-1}} w\, \mathcal{L}w\, du. \tag{21}$$

Put $q = n+1$, and let $\mathsf{W}^{2,q}$ be the space of functions $w$ on the sphere for which $\hat{w}$ belongs to the Sobolev space $W^{2,q}$ of the shell $\{1/2 < |x| < 2\}$, with the norm $\|w\|_{2,q}$ of $\hat{w}$ there. Let $\|\cdot\|_q$ be the norm of $L^q(\mathbb{S}^{n-1})$ with respect to $du$. Averages over rotations, as in the proof of Lemma 7.3, show that smooth functions are dense in $\mathsf{W}^{2,q}$. Hence (20) and (21) hold on $\mathsf{W}^{2,q}$.

**Lemma 11.6 (a one-sided bound for $\mathcal{L}$).** There is a constant $C = C(n,f)$ with the following property. Let $v$ be continuous on $\mathbb{S}^{n-1}$ and suppose that $\int v\, \mathcal{L}\xi\, du \geq 0$ for every nonnegative $\xi \in C^2(\mathbb{S}^{n-1})$. Then, with $z_v$ as in Section 7,

$$v(u_0) - z_v \cdot u_0 \leq C\int_{\mathbb{S}^{n-1}} v \det M\, du \qquad \text{for every } u_0 \in \mathbb{S}^{n-1}.$$

*Proof. The kernel.* Let $w \in \mathsf{W}^{2,q}$ and $\mathcal{L}w = 0$. Then $\operatorname{tr}\mathsf{B} = 0$, and (21) gives $\int \varphi \det M\, |\mathsf{B}|^2\, du = 0$. For $d = 1$ the identity (21) is trivial, but then $\operatorname{tr}\mathsf{B} = 0$ already means $\mathsf{B} = 0$. Hence in all cases $\mathsf{B} = 0$ and $\nabla^2\hat{w} = 0$ almost everywhere, so $w$ is linear.

*Inversion.* Let $\mathsf{X}$ be the space of $w \in \mathsf{W}^{2,q}$ with $z_w = 0$, and $\mathsf{Y}$ the space of $g \in L^q(\mathbb{S}^{n-1})$ with $z_g = 0$. By (20) with $w_1$ linear, $\mathcal{L}$ maps $\mathsf{X}$ into $\mathsf{Y}$. We show that it is invertible. Put $f_s = 1 - s + sf$ for $0 \leq s \leq 1$, and let $\mathcal{L}_s$ be the operator for $f_s$. Its matrix $\mathsf{P}_s(x)$ is continuous in $(s,x)$ and positive definite, and the statements above hold for every $\mathcal{L}_s$. By (19) and the interior estimate for equations with continuous coefficients [16, Theorem 9.11], applied to $\hat{w}$ on a larger shell and combined with homogeneity, for every $s$ there is a constant $C_s$ with

$$\|w\|_{2,q} \leq C_s\Big(\|\mathcal{L}_s w\|_q + \|w\|_q\Big), \qquad w \in \mathsf{W}^{2,q}.$$

We claim that $\|w\|_{2,q} \leq C\|\mathcal{L}_s w\|_q$ for $w \in \mathsf{X}$ with $C$ independent of $s$. Otherwise there are $s_k \to s$ and $w_k \in \mathsf{X}$ with $\|w_k\|_{2,q} = 1$ and $\|\mathcal{L}_{s_k} w_k\|_q \to 0$. Since $\mathsf{P}_s(x)$ is uniformly continuous in $(s,x)$ on the shell, the map $s \mapsto \mathcal{L}_s$ is continuous in the operator norm, so $\|\mathcal{L}_s w_k\|_q \to 0$. A subsequence converges in $L^q$, and the interior estimate for the differences $w_k - w_l$ shows that it converges in $\mathsf{W}^{2,q}$. Its limit $w \in \mathsf{X}$ has norm one and $\mathcal{L}_s w = 0$. By the first step $w$ is linear, and $z_w = 0$ gives $w = 0$, a contradiction. The operator $\mathcal{L}_0$ is a multiple of $\Delta_{\mathbb{S}} + d$, which vanishes only on the harmonics of degree one. Its range on $\mathsf{X}$ is closed by the claim and contains all finite sums of spherical harmonics of degrees other than one. These are dense in $\mathsf{Y}$, so $\mathcal{L}_0 : \mathsf{X} \to \mathsf{Y}$ is invertible. If $\mathcal{L}_s$ is invertible, then by the claim so is $\mathcal{L}_{s'}$ whenever $\|\mathcal{L}_{s'} - \mathcal{L}_s\| < 1/C$. Since $s \mapsto \mathcal{L}_s$ is uniformly continuous on $[0,1]$, finitely many steps from $\mathcal{L}_0$ show that every $\mathcal{L}_s : \mathsf{X} \to \mathsf{Y}$ is invertible. In particular $\mathcal{L} = \mathcal{L}_1$ is invertible.

*Approximate point masses.* Let $\eta_j \geq 0$ be smooth functions on the sphere with $\int \eta_j\, du = 1$ whose supports shrink to $u_0$, and put $g_j(u) = \eta_j(u) - z_{\eta_j} \cdot u$. Since $z_{\eta_j} = \omega_n^{-1}\int \eta_j(u)\, u\, du$, we have $g_j \geq -1/\omega_n$ and $\int |g_j|\, du \leq 1 + n$. Let $w_j \in \mathsf{X}$ solve $\mathcal{L}w_j = g_j$. If $\psi$ is measurable with $|\psi| \leq 1$, let $\xi \in \mathsf{X}$ solve $\mathcal{L}\xi = \psi - z_\psi \cdot u$. Then $|\xi| \leq C$, since $\mathsf{W}^{2,q}$ embeds in the continuous functions. As $z_{w_j} = 0$, (20) gives

$$\int w_j\, \psi\, du = \int w_j\, \mathcal{L}\xi\, du = \int \xi\, g_j\, du \leq C.$$

So $\int |w_j|\, du \le C$. By (19), $\operatorname{tr}(\mathsf{P}\nabla^2 \hat{w}_j) \ge -C$ for $1/2 < |x| < 3/2$. By homogeneity and polar coordinates, the $L^1$ norm of $\hat{w}_j$ on the shell $1/2 < |x| < 3/2$ is bounded uniformly in $j$ and $u_0$. The local maximum principle [16, Theorem 9.20] with exponent one, applied to $\hat{w}_j \in W^{2,q} \subset W^{2,n}$ in balls of radius $1/2$ centered on the unit sphere, now gives $w_j \le C$ with $C$ independent of $j$ and $u_0$.

*Conclusion.* The functional $\xi \mapsto \int v\, \mathcal{L}\xi\, du$ on $C^2(\mathbb{S}^{n-1})$ is nonnegative. Since $\varphi \in C^2(\mathbb{S}^{n-1})$ has a positive minimum, comparing $\xi$ with $\pm(\max|\xi|/\min\varphi)\,\varphi$ shows that this functional is bounded in the maximum norm, so it is integration against a finite measure $\Theta_v \ge 0$. By density $\int v\, \mathcal{L}w\, du = \int w\, d\Theta_v$ for $w \in \mathsf{W}^{2,q}$. Hence

$$\int v\, g_j\, du = \int w_j\, d\Theta_v \le C\, \Theta_v(\mathbb{S}^{n-1}) \le C \int \varphi\, d\Theta_v = C \int v\, \mathcal{L}\varphi\, du = C \int v \det M\, du,$$

where $C$ may change from one expression to the next. The left side is $\int v\, \eta_j\, du - \omega_n\, z_{\eta_j} \cdot z_v$ and tends to $v(u_0) - z_v \cdot u_0$. □

**Corollary 11.7 (weighted stability).** Under the hypotheses of Theorem 5 let $0 < |E| < \infty$, put $e_f = W_f(E)/V_f(E) - 1$ and define $\alpha_Z$ as for the Fraenkel asymmetry with balls replaced by translates of positive dilates of $Z$. Then

$$\alpha_Z(E) \le C(n, f)\, e_f^{1/2}.$$

The exponent is optimal.

*Proof.* Normalize $V_f(E) = 1$. Since $\alpha_Z \le 2$, we may assume that $e_f$ is small. Take $\tau$, $\varepsilon$, $K$, $D$ and $\tau_0$ as in Lemma 11.5 and $r = m_f(K)^{1/d}/(1+\tau)$. After a translation $0 \in \operatorname{int} D$. We apply Lemma 11.6 to $v = h_D - r\varphi$.

*The hypothesis.* Let $\xi \ge 0$ be in $C^2(\mathbb{S}^{n-1})$, and let $\chi \ge 0$ be continuous with compact support in $(0, \infty)$ and $\int_0^\infty \chi(t)\, t^{d-1}\, dt = 1$. If $h$ is positively homogeneous of degree one and smooth away from the origin, then (19) and (20) give

$$\int_{\mathbb{S}^{n-1}} h\, \mathcal{L}\xi\, du = \int_{\mathbb{S}^{n-1}} \xi\, \mathcal{L}h\, du = \int_{\mathbb{R}^n} \chi(|x|)\, \xi(x/|x|) \operatorname{tr}\left(\mathsf{P}(x)\nabla^2 h(x)\right) dx.$$

Apply this to averages of $h_D$ over rotations that converge to $h_D$. Their Hessians are nonnegative and converge weakly as measures to the distributional Hessian of $h_D$, whose absolutely continuous part is the pointwise Hessian. The singular part contributes a nonnegative term, since $\chi\xi \ge 0$ and $\mathsf{P}$ is positive definite. Dropping it and using Proposition 11.4(1), (20) and $\mathcal{L}\varphi = d \det M$, we get

$$\int h_D\, \mathcal{L}\xi\, du \ge \int \xi \det M \operatorname{tr}(M^{-1}Q)\, du \ge d\, r \int \xi \det M\, du = r \int \varphi\, \mathcal{L}\xi\, du.$$

*The integral.* As in the proof of Proposition 5.1, for almost every $u$ the set $\nu^{-1}(u)$ is a single point of $A$. Moreover $h_D \ge 0$. The area formula, Proposition 11.4(3) and the divergence theorem give

$$\int_{\mathbb{S}^{n-1}} h_D \det M\, du \le \int_A (x \cdot \nu)\, G \det M(\nu)\, dS \le r^{-d} \int_{\partial D} x \cdot \nu\, dS = r^{-d}\, n\, |D|.$$

By (16) and the inequality $V_f(D) \le W_f(D)$ of Theorem 5,

$$\frac{1}{n|Z|} \int_{\mathbb{S}^{n-1}} v \det M\, du \le r^{-d}\, m_f(D)^{n/d} - r \le C\tau.$$

The last step uses $r^d = (1+\tau)^{-d} m_f(K)$ and $m_f(D) \le m_f(K) + C\tau$, where $m_f(K)$ lies between two positive constants.

*The enclosing body.* Put $z = z_v$, which is the Steiner point of $D$ since $\varphi$ is even. Lemma 11.6 gives $h_D(u) - z \cdot u \le r\varphi(u) + C\tau$ on the sphere. Moreover $r^n = (1+\tau)^{-n} W_f(K) \le (1+\tau)^{-n}(1+\tau/2) < 1$. Since $\varphi$ has a positive minimum on the sphere, $D \subset z + (1 + C\tau)Z$. The body $z + Z$ has the volume of $E$, and $K \subset E \cap D$. Therefore

$$\alpha_Z(E) \le 2V_f\Big(E \setminus (z+Z)\Big) \le 2\Big(1 - V_f(K)\Big) + 2\Big((1+C\tau)^n - 1\Big) \le \frac{2e'}{\tau} + C\tau.$$

If $e_f = 0$, take $\varepsilon = \tau^2$, so that $e' = 2\tau^2 \le \tau/2$ for $\tau \le 1/4$, and let $\tau \downarrow 0$. If $e_f > 0$, take $\varepsilon = e_f$ and $\tau = e_f^{1/2}$, so that $e' = 3e_f \le \tau/2$ for $e_f \le 1/36$. Lemma 11.5 applies once $\tau \le \tau_0$. This proves the estimate.

To see why no exponent above $1/2$ is possible, take $\mathsf{T}_t = \operatorname{diag}(\exp t, \exp(-t), 1, \ldots, 1)$ in an orthonormal basis of principal axes of $\Sigma = \int_Z x \otimes x\, dx$. By the surface change of variables, $\operatorname{shad}_f(\mathsf{T}_t Z) = \int_{\partial Z} \varphi(\mathsf{T}_t^{-\top} \nu)\, d\mathcal{H}^{n-1}$ is $C^2$ in $t$ and has a minimum at zero. Thus $e_f(\mathsf{T}_t Z) = O(t^2)$. The centroid stays zero and the first diagonal entry of $\mathsf{T}_t \Sigma \mathsf{T}_t^{\top}$ changes by $(\exp(2t) - 1)\Sigma_{11}$. Comparing first and second moments with those of translates of $Z$ as in Proposition 8.1 gives $\alpha_Z(\mathsf{T}_t Z) \ge c|t|$ for small $|t|$. □

The constant in Corollary 11.7 is not explicit, since the proof of Lemma 11.6 uses a compactness argument. For convex $E$ the estimate also follows from (14) and the quantitative Wulff inequality [11, Theorem 1.1], with a constant that depends only on $n$, since $1 + e_f = (1 + \delta)^{n/d}$ for the deficit $\delta$ used there. For Borel sets the constant cannot be chosen independently of $f$. Indeed, let $E = U^n$ be the example after Proposition 11.1, with $U$ compact, and let $f_i$ be positive continuous even functions such that $f_i\, d\sigma$ converges weakly to the measure with mass $1/2$ at each of $\pm e_1, \ldots, \pm e_n$. As in the proof of Proposition 11.1, $Z_{f_i}$ converges to a cube, and the upper limit of $\operatorname{shad}_{f_i} E$ is at most the corresponding integral for the limit measure. Equality holds in Proposition 11.1 for that measure and $E$, so $e_{f_i}(E) \to 0$. But $\alpha_{Z_{f_i}}(E)$ stays bounded away from zero, since an interval of length $|U|$ cannot contain almost all of $U$.

## 12. Petty's projection inequality for Borel sets

As in Section 2, $u \mapsto a_E(u)$ is measurable for the completion of $\sigma$. For a convex body $K$, $\omega_{n-1} a_K$ is the support function of the projection body $\Pi K$, and the volume of its polar body is $|\Pi^\circ K| = \omega_n \int_{\mathbb{S}^{n-1}} (\omega_{n-1} a_K)^{-n}\, d\sigma$. Thus Petty's projection inequality $|K|^{n-1} |\Pi^\circ K| \le (\omega_n/\omega_{n-1})^n$ [29] is (5) for convex bodies. For a set of finite perimeter the corresponding boundary expression in the affine Sobolev and projection inequalities [24, 32, 33] is $\frac{1}{2} \int |\nu_E \cdot u|\, d|D1_E|$. It counts intersections with multiplicity. The proof of Lemma 10.1 shows that it dominates $\mathcal{H}^{n-1}(\pi_u E^{(1)})$. Consequently (5) applied to $E^{(1)}$ implies the corresponding finite-perimeter bound.

**Lemma 12.1 (affine invariance).** Let $\mathsf{T}$ be an invertible linear map, $E$ a Borel set and $u \in \mathbb{S}^{n-1}$, and put $v = \mathsf{T}u/|\mathsf{T}u|$. Then

$$|\mathsf{T}u|\, a_{\mathsf{T}E}(v) = |\det \mathsf{T}|\, a_E(u). \tag{22}$$

*Proof.* Let $Y = \pi_u E \subset u^\perp$ and $S = \{y + su : y \in Y,\ 0 \le s \le 1\}$, so that $|S| = \mathcal{H}^{n-1}(Y)$. The image $\mathsf{T}S$ is the union of the segments $[z, z + \mathsf{T}u]$ over $z \in \mathsf{T}Y$, and $\mathsf{T}Y$ lies in the hyperplane $\mathsf{T}(u^\perp)$, which does not contain $v$. So every line parallel to $v$ that meets $\mathsf{T}S$ meets $\mathsf{T}Y$ in one point and $\mathsf{T}S$ in a segment of length $|\mathsf{T}u|$, and $|\mathsf{T}S| = |\mathsf{T}u|\, \mathcal{H}^{n-1}(\pi_v \mathsf{T}Y)$. For $x \in E$, $\mathsf{T}x = \mathsf{T}\pi_u x + (x \cdot u)\, \mathsf{T}u$, so $\pi_v \mathsf{T}Y = \pi_v \mathsf{T}E$. Since $|\mathsf{T}S| = |\det \mathsf{T}|\, |S|$, this is (22). □

To see the role of the centroid body, take a Borel version of $a_E$ bounded below by a positive constant as in the proof below. Set $S = \{tu : 0 \le t \le 1/a_E(u)\}$, with $1/\infty = 0$. In the nontrivial case $|S| > 0$, polar coordinates give

$$\int_S |x \cdot y|\, dy = \frac{n\omega_n}{n+1} \int_{\mathbb{S}^{n-1}} |x \cdot u|\, a_E(u)^{-n-1}\, d\sigma(u) = \frac{2n\omega_n}{n+1} h_{Z_f}(x)$$

for $f = a_E^{-n-1}$. This explains the power in the weight. The argument does not require $S$ to be convex or the projection measures of $E$ to be continuous.

*Proof of Theorem 6. A weighted comparison.* Let $f \ge 0$ be a bounded even function on $\mathbb{S}^{n-1}$, measurable for the completion of $\sigma$, with $\int f\, d\sigma > 0$, let $Z_f$ be as in Proposition 11.1, and let $C_f = sZ_f$ be the dilate of $Z_f$ with $V(C_f) = 1$. We claim that every Borel set $E$ with $V(E) = 1$ satisfies

$$\int f\, a_{C_f}\, d\sigma \le \int f\, a_E\, d\sigma, \tag{23}$$

with $f\, a_E = 0$ where $f = 0$. Indeed, $\omega_{n-1} \int f\, a_E\, d\sigma = \operatorname{shad}_f E$, Proposition 11.1 gives $\operatorname{shad}_f E \ge n\, |Z_f|^{1/n} |E|^{(n-1)/n}$, and (14), whose proof applies to every even $f \in L^1(\sigma)$, shows that equality holds for $C_f$.

*The inequality.* By scaling we may assume $V(E) = 1$. The set $E$ contains a compact set $E_0$ with $|E_0| > 0$, and by Fubini's theorem along each direction, $a_E \geq a_{E_0} \geq c_E := |E_0|/(\omega_{n-1} \operatorname{diam} E_0) > 0$ everywhere. Put $I = \int a_E^{-n}\, d\sigma \leq c_E^{-n}$. If $I = 0$ there is nothing to prove. Otherwise let $f = a_E^{-n-1}$, with $f = 0$ where $a_E = \infty$, and $g = a_{C_f}$. Then $f$ is bounded and even with $\int f\, d\sigma > 0$, and (23) gives $\int f\, g\, d\sigma \leq \int f\, a_E\, d\sigma = I$. Petty's inequality for the convex body $C_f$ gives $\int g^{-n}\, d\sigma \leq 1$. Since $f^{n/(n+1)} = (fg)^{n/(n+1)} (g^{-n})^{1/(n+1)}$, Hölder's inequality gives

$$I = \int f^{n/(n+1)}\, d\sigma \leq \left( \int fg\, d\sigma \right)^{n/(n+1)} \left( \int g^{-n}\, d\sigma \right)^{1/(n+1)} \leq I^{n/(n+1)},$$

so $I \leq 1$, which is (5).

*Equality.* If $I = 1$, all three inequalities are equalities. In particular $\int g^{-n} = 1$, and by the equality case of Petty's inequality $C_f$ is an ellipsoid $Q_0$. Equality in Hölder's inequality gives $fg = \lambda g^{-n}$ almost everywhere for a constant $\lambda > 0$. Hence $f > 0$ almost everywhere, $a_E = \lambda^{-1/(n+1)} g$ almost everywhere, and $1 = I = \lambda^{n/(n+1)}$. Hence $a_E = a_{Q_0}$ almost everywhere. Put $Q = Q_0$, so that $|Q| = |E|$, and let $\mathsf{T}$ be linear with $|\det \mathsf{T}| = 1$ such that $\mathsf{T}Q$ is a translate of $B^n$. The map $u \mapsto \mathsf{T}u/|\mathsf{T}u|$ is a smooth diffeomorphism of the sphere, so it preserves null sets in both directions. By (22) for $E$ and $Q$, $a_{\mathsf{T}E} = a_{B^n} = 1$ almost everywhere, so $m(\mathsf{T}E) = 1 = V(\mathsf{T}E)$. By Theorem 1, $\mathsf{T}E$ agrees with a unit ball up to a null set, so $E$ agrees with a translate $Q'$ of $Q$. Since $a_E = a_{Q'}$ almost everywhere, (4) gives (2) with $C = Q'$. If $E$ is compact, $Q' \setminus E$ is relatively open in $Q'$ and null, hence empty. Conversely, if (2) holds for a solid ellipsoid $C$, then (4) gives $a_E = a_C$ almost everywhere, and $|C| = |E|$, so both sides of (5) agree with those for $C$. □

**Open questions.** Can the constant in Theorem 2 grow only polynomially with dimension? Even in the plane we know neither the optimal global constant nor whether a maximizing set exists. At large asymmetry the planar bounds leave open whether $q(1 + e2\min(s))$ has a limit. At small asymmetry the sharp coefficient in dimensions $n \geq 3$ is also undetermined.

What rigidity survives for densities that vanish on sets of positive measure? Finally, in view of the stability theory for convex bodies [4], what is the optimal rate at which the deficit in (5) controls the distance in measure of a Borel set from an ellipsoid of equal volume?

## Appendix A. Proof of Lemma 3.2

The proof follows [21, Lemma 3.2].

*Normal coordinates.* Let $u_0$ be the outer normal at $p$. The supporting hyperplane of $C$ with normal $u_0$ meets $C$ only at $p$, since a segment of $\partial C$ through $p$ would contradict the positive definite second fundamental form. Since the face $\{x \in C : x \cdot u = h_C(u)\}$ depends upper semicontinuously on $u$, for $u$ near $u_0$ it lies in the part of $\partial C$ that is $C^2$ with positive curvature, where it is a single point. So there is a closed cap $N \subset \mathbb{S}^{n-1}$ about $u_0$ on which the inverse Gauss map $\zeta : N \to \partial C$ is $C^1$, with differential $R(u)$, the matrix of the radii of curvature, positive definite. Let $\varrho_5 > 0$ be a lower bound for the eigenvalues of $R(u)$ on $N$, and let $N'$ be a smaller closed cap about $u_0$ in the interior of $N$.

Put $\xi(u, s) = \zeta(u) - s\, u$. This map is only $C^1$, and it is defined also for small $s < 0$. The differential of $\xi$ at $(u, 0)$ is invertible for every $u \in N$, and $\zeta$ is injective, since $\zeta(u)$ has outer normal $u$. By the inverse function theorem, applied to this extension, and the compactness of $N'$, there are $s_1 \in (0, \varrho_5)$ and a neighborhood $U$ of $p$ with the following properties. The map $\xi$ is injective on $N' \times [0, s_1)$, and every point of $C \cap U$ at distance less than $s_1$ from $\partial C$ is $\xi(u, s)$ for a unique $(u, s) \in N' \times [0, s_1)$.

Indeed, if $x \in C \cap U$ has $\operatorname{dist}(x, \partial C) = s < s_1$ and $q \in \partial C$ is a nearest point, then $|q - p| \leq 2|x - p|$, so for $U$ small $\nu(q) \in N'$ and $x = q - s\nu(q) = \xi(\nu(q), s)$. Uniqueness is the injectivity of $\xi$.

After decreasing $s_1$, the closed ball of radius $s_1$ about $\xi(u, s_1)$ lies in $C$ for every $u \in N'$. Indeed, near each point $\zeta(u)$, $u \in N'$, the boundary $\partial C$ is the graph of a function over its tangent hyperplane, on charts whose size does not depend on $u$, and the inward height of this graph at horizontal distance $|v|$ is at most $\Gamma|v|^2$ for a constant $\Gamma$, by compactness and the $C^2$ regularity of $\partial C$ near $p$. A ball of radius $\varrho_4$ that touches the tangent hyperplane at $\zeta(u)$ from inside has its lower boundary at height $\varrho_4 - \sqrt{\varrho_4^2 - |v|^2} \geq |v|^2/(2\varrho_4)$ above the tangent hyperplane at horizontal distance $|v|$, which exceeds $\Gamma|v|^2$ for $0 < |v| \leq \varrho_4$ when $\varrho_4 < 1/(2\Gamma)$. So for small $\varrho_4$ it lies in $C$, and we take $s_1 \le \varrho_4$. Consequently, for $u \in N'$ and $0 \le s \le s_1$ the ball $\bar{B}(\xi(u,s),s)$ lies in $C$, and $\operatorname{dist}(\xi(u,s),\partial C) = s$.

The Jacobian of $\xi$ is $J(u,s) = \det(R(u) - s\,I)$, and $J(u_0,0) = 1/G$, where $G$ is the Gauss curvature at $p$.

*The volume.* Since $K \cap \partial C = \{p\}$ and $K$ is compact, $K \setminus U \subset K_t$ for small $t$. So for small $t$ every point of $K \setminus K_t$ is $\xi(u,s)$ for a unique $(u,s) \in N' \times [0,t)$. Put $\varkappa(u,s) = 1_K(\xi(u,s))$. Its support in $N' \times [0,t)$ shrinks to $(u_0,0)$ as $t \to 0$. With $\mathcal{I}(t) = \int_{N'} \int_0^t \varkappa\, ds\, du$ we obtain

$$|K| - |K_t| = \int_{N'} \int_0^t \varkappa\, J\, ds\, du = (1 + o(1))\, \frac{\mathcal{I}(t)}{G}. \tag{24}$$

*The projections.* Fix $w \in \mathbb{S}^{n-1}$. For $u \in N \cap w^\perp$, the point $\pi_w \zeta(u)$ is the point of $\partial(\pi_w C)$ with outer normal $u$, since the support function of $\pi_w C$ is the restriction of that of $C$ to $w^\perp$. The radii of curvature of $\pi_w C$ there form the compression $R_w(u)$ of $R(u)$ to $u^\perp \cap w^\perp$, that is, its restriction to this subspace followed by the orthogonal projection onto it. For $n = 2$ the compression acts on the zero space and has determinant one. By Cauchy's interlacing theorem the eigenvalues of $R_w(u)$ are at least $\varrho_5$. The map $(u,s) \mapsto \pi_w \xi(u,s)$ gives normal coordinates in $\pi_w C$, with Jacobian $J_w(u,s) = \det(R_w(u) - sI)$. For $u \in N' \cap w^\perp$ and $s < s_1$ we have $B(\xi(u,s),s) \subset C$, and hence $B(\pi_w \xi(u,s),s) \subset \pi_w C$.

These coordinates are injective on $(N' \cap w^\perp) \times [0,s_1)$. Let $u \in N' \cap w^\perp$, put $p_u = \pi_w \zeta(u)$, and let $z = \pi_w \xi(u,s) = p_u - su$ with $0 < s < s_1$. The ball $\bar{B}(\xi(u,s_1),s_1)$ lies in $C$, and since $u \perp w$ its projection is the ball of radius $s_1$ about $p_u - s_1 u$, which lies in $\pi_w C$. The ball $\bar{B}(z,s)$ lies in this ball and meets its boundary only at $p_u$, so every point of $\bar{B}(z,s)$ other than $p_u$ is an interior point of $\pi_w C$. Since $p_u \in \partial(\pi_w C)$, the point $p_u$ is the only point of $\partial(\pi_w C)$ at distance at most $s$ from $z$. Thus $z$ determines $s = \operatorname{dist}(z,\partial(\pi_w C))$ and $u = (p_u - z)/s$.

For $s = 0$, suppose that $p_u = p_{u'}$ with $u, u' \in N' \cap w^\perp$. Then $u'$ is an outer normal of $\pi_w C$ at $p_u$, so $u' \cdot \zeta(u) = u' \cdot p_u = h_C(u')$, and $u'$ is an outer normal of $C$ at $\zeta(u)$. Since $\partial C$ is $C^1$ there, $u' = u$. The distance to $\partial(\pi_w C)$ distinguishes the cases $s > 0$ and $s = 0$.

Every $y \in K_t$ satisfies $B(y,t) \subset C$, so $\pi_w K_t$ stays at distance at least $t$ from $\partial(\pi_w C)$. Hence, for $t < s_1$, the points $\pi_w \xi(u,s)$ with $\varkappa(u,s) = 1$ and $s < t$ lie in $\pi_w K \setminus \pi_w K_t$, and they are parametrized injectively. On a great subsphere we also write $du$ or $dw$ for $\mathcal{H}^{n-2}$. Therefore

$$\mathcal{H}^{n-1}(\pi_w K) - \mathcal{H}^{n-1}(\pi_w K_t) \ge \int_{N' \cap w^\perp} \int_0^t \varkappa\, J_w\, ds\, du. \tag{25}$$

*The average over $w$.* The orthogonal group $O(n)$ acts transitively on the pairs $(u,w)$ of orthogonal unit vectors, also for $n = 2$, so these pairs carry an $O(n)$-invariant measure that is unique up to a constant factor. Both sides below are such measures with total mass $n\omega_n\, d\, \omega_{n-1}$, so $\int_{\mathbb{S}^{n-1}} \int_{\mathbb{S}^{n-1} \cap w^\perp} g\, du\, dw = \int_{\mathbb{S}^{n-1}} \int_{\mathbb{S}^{n-1} \cap u^\perp} g\, dw\, du$ for every nonnegative Borel function $g$. Integrating (25) against $dw/(n\omega_n)$ and exchanging the order in this way gives

$$\operatorname{shad} K - \operatorname{shad} K_t \ge \frac{1}{n\omega_n} \int_{N'} \int_0^t \varkappa(u,s) \left[ \int_{\mathbb{S}^{n-1} \cap u^\perp} J_w(u,s)\, dw \right] ds\, du. \tag{26}$$

For a positive definite form $\Xi$ on $u^\perp$ and a unit vector $w \perp u$, the determinant of the compression of $\Xi$ to $u^\perp \cap w^\perp$ is $\det \Xi \cdot (\Xi^{-1} w \cdot w)$, by Cramer's rule. For $\Xi = R(u)$ this is $k_u(w)/G(u)$, where $k_u(w)$ is the normal curvature of $\partial C$ at $\zeta(u)$ in the direction $w$, and $G(u)$ and $H_C(u)$ denote the Gauss curvature and the trace of the second fundamental form of $\partial C$ at $\zeta(u)$, so that $G(u_0) = G$ and $H_C(u_0) = H_C$. The mean of $k_u$ over the unit sphere of $u^\perp$, whose area is $d\,\omega_{n-1}$, is $H_C(u)/d$. So the bracket in (26) equals $(1 + o(1))\, \omega_{n-1} H_C/G$, uniformly on the support of $\varkappa$, and

$$\operatorname{shad} K - \operatorname{shad} K_t \ge (1 + o(1))\, \frac{\omega_{n-1} H_C}{n\omega_n G}\, \mathcal{I}(t).$$

Dividing by $\omega_{n-1}$ and comparing with (24) gives the lemma. □

# Appendix B. Global constants in dimensions two and three

The general estimate raises the diameter to the power $n + 1$. In dimensions two and three we can instead count the lines whose two endpoints are on the missing boundary. The resulting quadratic inequalities have two branches. A bound on mean support selects the smaller branch. We give the constants in terms of the thresholds at which the estimates meet.

Use the normalization of Section 6 throughout this appendix. Write $z$ for the Steiner point of $D$ and $h = h_{D-z}$. Since $D = D_0 + \rho B^n$, the point $z$ is also the Steiner point of $D_0$ and belongs to $D_0$. Indeed it is the average of the supporting points $\nabla h_{D_0}$ over directions of differentiability, by integration by parts on the sphere. Thus $\rho \le h \le R$, where $R$ is the first bound in Proposition 7.4. The lower bound on $I_z$ in Proposition 6.4 improves to

$$I_z \ge \frac{\omega_n}{\omega_{n-1}} \left[ r^d \bar{h} + \rho(a - r^d) \right].$$

This is Lemma 5.4 with $t = \rho$, multiplied by $\omega_n/\omega_{n-1}$.

## B.1. The plane

**Proposition B.1.** Set

$$\tau_2 = \frac{\pi}{8 + 2\pi}, \qquad F(v) = 1 - \frac{\pi^2}{64(1 + v)}, \qquad \beta = \frac{F(\tau_2)}{\tau_2}.$$

Then $C_2^{\mathrm{opt}} \le 2\sqrt{\beta} < 4$.

*Proof.* The threshold $\tau_2$ ensures that the smaller root applies in the chord estimate below, and $F$ comes from the planar lower bound in Proposition 9.7. For later use, $7/32 < \tau_2 < 2/9$ and $15/4 < \beta < 4$. Indeed $25/8 < \pi < 22/7$ gives $7/32 < 25/114 < \tau_2 < 11/50$ and $8(1 + \tau_2) < 244/25 < 625/64 < \pi^2 < 10$, so $27/32 < F(\tau_2) < 7/8$.

Suppose $0 < \tau < \tau_2$. Put $B = (\bar{h} - r)/r$, $x = \delta_A/r$ and $y = a_*/r$. Averaging widths gives $m(D) = \bar{h}$. Thus $0 \le x \le \tau$, $B = \tau - x + y$, and $R = r(1 + \pi B/2)$. With $a/r = 1 + \tau - x$, the improved lower bound and the proof of (8), retaining the factor $a^2$, give

$$\tfrac{\pi}{2}(r^2 B + ar) \le \tfrac{\pi}{2}a^2 + 2\delta_A R.$$

Divide by $\pi r^2/2$ and collect the terms in $B$ to obtain

$$(1 - 2x)B \le (1 + \tau - x)(\tau - x) + \frac{4}{\pi}x.$$

The right side is convex in $x$. At $0$ it is $\tau(1 + \tau) < 1/2$. At $\tau$ it is $4\tau/\pi < (1 - 2\tau)/2$ by the choice of $\tau_2$. Comparison with the line $(1 - 2x)/2$ gives $y \le B < 1/2$.

For a chord of length $l$ in direction $u$ with endpoints $v, w$, put $c_v = |u \cdot \nu(v)|$ and likewise for $w$. The rolling discs give $c_v, c_w \le l/(2r)$. The two signed scalar products have opposite signs, so

$$\frac{c_v c_w}{l} \le \frac{c_v + c_w}{4r} \le \frac{|\nu(v) - \nu(w)|}{4r}.$$

The mean distance of two independent points of the unit circle with the same probability law is at most $4/\pi$. Indeed the absolutely convergent Fourier expansion

$$2|\sin(t/2)| = \frac{4}{\pi} - \frac{8}{\pi} \sum_{j \ge 1} \frac{\cos(jt)}{4j^2 - 1}$$

follows by integrating against the cosines. At the difference of two independent angles each cosine has expectation equal to a squared modulus. Apply this to the normals on $M_*$ with normalized arclength, the case $a_* = 0$ being immediate. Every line meeting $D$ and missing $K$ has both endpoints in $M_*$ up to a null set. Lemma 6.3 gives

$$a_* - \delta_A \le \frac{(2\pi a_*)^2}{4\pi} \frac{1}{4r} \frac{4}{\pi} = \frac{a_*^2}{r}, \qquad y - y^2 \le x.$$

Since $y < 1/2$ and $x < 2/9$, we obtain $y \le 3x/2$ by evaluating $s - s^2$ at $3x/2$. Thus $B \le 3\tau/2$ and $R \le (1 + c\tau)/(1 + \tau)$ with $c = 3\pi/4$.

Now normalize $V(E) = 1$. For $e = e(E) < \beta\tau_2^2$ choose $e' = e + 2\varepsilon < \beta\tau_2^2$ and $\tau = \sqrt{e'/\beta}$. Since $\beta\tau_2 = F(\tau_2) < 1$, we have $e' < \tau < \tau_2$. Put $p = 1 - V(K_1) \le \beta\tau$ and $\theta^2 = W(K_1)$, so $K_1 = \theta K$ and $\theta^2 r^2 \le (1 + \tau)r^2 \le 1$. The radial function of $D - z$ is bounded by $h$. The convex function $s \mapsto [\theta^2 s^2 - 1]_+$ vanishes at $r$ and lies below its secant on $[r, R]$. Averaging gives

$$V\left(\theta(D - z) \setminus \bar{B}(0, 1)\right) \le \int [\theta^2 h^2 - 1]_+ \, d\sigma \le \frac{2}{\pi}[\theta^2 R^2 - 1]_+,$$

because $(\bar{h} - r)/(R - r) = 2/\pi$ for $R > r$. For $R = r$ the left side vanishes. Comparing $E$ with the unit disc centered at $\theta z$ and using Lemma 6.1 yields

$$\frac{\alpha(E)}{2} \le p + \frac{2}{\pi}\left[(1 + e' - (1 + \tau)p)R^2 - 1\right]_+.$$

By convexity in $p$ it suffices to check $0$ and $\beta\tau$. At the latter endpoint the positive part vanishes, since $R \le 1 + (c - 1)\tau$ and $2(c - 1) < \beta$. Indeed $(1 - u)(1 + u/2)^2 \le 1$ for $0 \le u \le 1$. At zero use $e' \le \tau$ and

$$\frac{2}{\pi}\left[(1 + \tau)R^2 - 1\right] \le \tau \, \frac{2}{\pi} \, \frac{2c - 1 + c^2\tau}{1 + \tau} < \frac{15}{4}\tau < \beta\tau,$$

where $c < 12/5$, $\tau < 2/9$ and $\pi > 3$ suffice. Letting $\varepsilon \downarrow 0$ proves $\alpha(E)/2 \le \sqrt{\beta e}$.

For $\beta\tau_2^2 \le e < \infty$, apply Proposition 9.7 at $s = \alpha(E)$ when $\alpha(E) > 0$. This gives $\alpha(E)/2 \le F(e)$. The function $F(v)/\sqrt{v}$ decreases on $(0, \infty)$ since $F(v) - 2vF'(v) = 1 - \pi^2(1 + 3v)/(64(1 + v)^2) > 0$, using $(1 + 3v)/(1 + v)^2 \le 2$. As $\beta\tau_2^2 < \tau_2$, we obtain

$$\frac{\alpha(E)}{2\sqrt{e}} \le \frac{F(\beta\tau_2^2)}{\sqrt{\beta}\,\tau_2} \le \frac{F(\tau_2)}{\sqrt{\beta}\,\tau_2} = \sqrt{\beta}.$$

The case $e = \infty$ is immediate. □

## B.2. Three dimensions

We use the three-dimensional case of Minkowski's quadratic inequality. It is a special case of the Alexandrov-Fenchel inequality, and we prove this case directly.

$$m(D) = \int_{\mathbb{S}^2} \left(h^2 - \tfrac{1}{2}|\nabla_{\mathbb{S}} h|^2\right) d\sigma \le \bar{h}^2.$$

Indeed the support function of a planar projection is the restriction of $h$ to the corresponding great circle. Apply the planar area formula used in Lemma 9.2 and average over circles. At a given direction the mean squared derivative over unit tangent vectors is half the squared gradient. This proves the identity, first for smooth support functions and then by rotation smoothing in $H^1$ and uniform convergence. The inequality follows by expansion in spherical harmonics, since the first positive eigenvalue of $-\Delta_{\mathbb{S}^2}$ is $2$.

**Proposition B.2.** Set $A_0 = 3\sqrt{2}/4$ and for $0 \le u \le 1/16$ put

$$F_0(u) = A_0(1 + u)^{3/2} - u/2, \qquad F_1(u) = \frac{A_0(1 - u/2) - 3u/2}{1 - 3u}.$$

Let $\lambda_3$ be the unique intersection in $(0, 1/16)$ given by

$$\max\{F_0(\lambda_3), F_1(\lambda_3)\}^2 - 1 = \frac{1 + \sqrt{1 - 16\lambda_3}}{8}.$$

Then

$$C_3^{\mathrm{opt}} \le 2\sqrt{\beta}, \qquad \beta = \max\left\{\frac{1}{\sqrt{1 + \lambda_3} - 1}, \frac{36}{\log 2}\right\} < 64.$$

*Proof.* Both functions are strictly increasing. Indeed $F_0'(u) = (3A_0\sqrt{1 + u} - 1)/2$ and $F_1'(u) = (5A_0 - 3)/(2(1 - 3u)^2)$. The left side of the defining equation starts at $1/8$, while the right side decreases from $1/4$ to $1/8$. This proves existence and uniqueness.

Suppose $0 < \tau < 1/\beta$. Put $\lambda = (1+\tau)^2 - 1 < \lambda_3$, $H = \hbar/r$, $x = \delta_A/r^2$ and $y = a_*/r^2$. We have $0 \le x \le \lambda$, $a/r^2 = 1 + \lambda - x$ and $R = r(2H-1)$. Let $\eta_A$ be the measure of lines entering through $A$ and exiting outside $A$. By reversal $\eta_A \le \delta_A$, and the lines with both endpoints on $A$ have measure $a - \eta_A$. Keeping this exact measure in the Cauchy-Schwarz step of Proposition 6.4 gives

$$I_z \le \sqrt{2}\, a\sqrt{a - \eta_A} + 2\eta_A R \le \sqrt{2}\, a^{3/2} + \eta_A(2R - \sqrt{a/2}).$$

Use $\sqrt{a} \ge r$ and $2R - r/\sqrt{2} > 0$. The improved lower bound for $I_z$ with $\rho = r/2$ gives, on dividing by $4r^3/3$,

$$H + \frac{1}{2}(\lambda - x) \le A_0(1 + \lambda - x)^{3/2} + x\left[\frac{3}{2}(2H-1) - A_0/2\right].$$

The right side minus the left side is convex in $x$. It must be nonnegative at one of the endpoints. At $x = 0$ this implies $H \le F_0(\lambda)$, and at $x = \lambda$ it implies $H \le F_1(\lambda)$. Thus

$$y \le m(D)/r^2 - 1 \le H^2 - 1 < \frac{1 + \sqrt{1 - 16\lambda}}{8}.$$

Every line meeting $D$ and missing $K$ has both endpoints in $M_*$, apart from tangent lines. The rolling balls of radius $r/2$ give $|u \cdot \nu| \le |y_\ell - x_\ell|/r$ at either endpoint. By Lemma 6.3 the measure of these lines is at most $(4\pi a_*)^2/(4\pi^2 r^2)$. Since it equals $a_* - \delta_A$, we obtain $y - 4y^2 \le x$. The larger root of $s - 4s^2 = x$ is at least $(1 + \sqrt{1 - 16\lambda})/8$, which we have excluded. The smaller root is $2x/(1 + \sqrt{1 - 16x}) \le 2x$. Thus $m(D) \le 1 + \delta_A \le 1 + 2\tau$.

Lemma 7.1 and Proposition 5.3 give $H \le (1+\tau)^3(1+2\tau)^{3/2} \le \exp(6\tau)$. Hence $R/r = 2H - 1 \le \exp(12\tau)$ and

$$(1+\tau)R^3 \le \exp(36\tau) \le 2^{\beta\tau} \le 1 + \beta\tau.$$

Lemma 8.2 now gives the asserted bound.

For the comparison with $64$, let $u_0 = (65/64)^2 - 1 = 129/4096$. Use $A_0 < 10607/10000$ and $\sqrt{1 + u_0} = 65/64$. Clearing denominators gives

$$\frac{1101}{1000} - F_0(u_0) > \frac{2907613}{524288000}, \qquad \frac{1101}{1000} - F_1(u_0) > \frac{17939}{74180000}.$$

Hence $F_i(u_0)^2 - 1 < 213/1000$ for $i = 0, 1$. Since $213 \cdot 148 \cdot 4096 - 129 \cdot 10^6 = 122304 > 0$, we have

$$\frac{213}{1000}\left(1 - 4\frac{213}{1000}\right) > \frac{129}{4096},$$

so the larger root exceeds $213/1000$. Hence $\lambda_3 > u_0$. Finally $\log 2 > 2/3$ by strict convexity of $1/t$ on $[1, 2]$. This proves $\beta < 64$. □

# Appendix C. Proof of Proposition 9.7

## C.1. Lines and local volume

In Proposition 9.1 take $N = \lceil q^{-1} \rceil$. Then $\alpha(E) = 2(1 - 1/N) \ge s$ and $1 + e(E) \le \lceil q^{-1} \rceil^{1/d}$. For the lower bound put $R = q^{-1/n}$ and dilate $E$ so that $V(E) = R^n$. The condition $\alpha(E) \ge s$ means $V(E \cap B(x, R)) \le 1$ for every $x$.

Write $\mathcal{X}f(\ell) = \int_\ell f$ for integration with respect to length and $k(x) = |x|^{-d}$. Fubini and polar coordinates about $x$ give

$$\int \mathcal{X}f\, d\mu = \frac{\int f}{\omega_d}, \qquad \int \mathcal{X}f\, \mathcal{X}h\, d\mu = \frac{2}{n\omega_n\omega_d} \iint f(x)h(y)k(x-y)\, dx\, dy \tag{27}$$

for nonnegative Borel functions. On bounded domains the second identity also holds for signed $L^2$ functions by the kernel bound used below.

**Lemma C.1 (local mass bound).** Let $c > 0$, $a \geq 0$ and let $F$ be a Borel function with $0 \leq F \leq c$ and $\int F \leq c\omega_n a^n$. Then for every $x$

$$\int k(x - y)F(y)\,dy \leq c\,n\omega_n a.$$

*Proof.* For $a > 0$, the difference $F - c\mathbf{1}_{B(x,a)}$ has nonpositive integral. Multiplication by $k(x - y) - a^{-d}$ gives a nonpositive function on both sides of the sphere. The conclusion follows by integrating $ck$ over the ball. The zero case is immediate. □

For each $x$, Lemma C.1 with $c = a = 1$ bounds $\int_{E \cap B(x,R)} k(x - y)\,dy$ by $n\omega_n$, since $V(E \cap B(x, R)) \leq 1$. For $|x - y| > R$ use the ball average over $B(y, R)$, which dominates $k(x - y)$ since $\Delta k = d|x|^{-d-2} > 0$ away from zero. Hence

$$\int_{E \setminus B(x,R)} k(x - y)\,dy \leq \int k(x - z)F(z)\,dz \leq n\omega_n R^{2-n}. \tag{28}$$

Here $F = (\mathbf{1}_E * \mathbf{1}_{RB^n})/(\omega_n R^n)$. Since $F \leq R^{-n}$ and $\int F = \omega_n R^n$, Lemma C.1 applies with $a = R^2$ and $c = R^{-n}$.

For $n = 2$, these estimates give $\int (\mathcal{X}\mathbf{1}_E)^2\,d\mu \leq 2\pi R^2$, while $\int \mathcal{X}\mathbf{1}_E\,d\mu = \pi R^2/2$. Cauchy-Schwarz on lines meeting $E$ gives $m(E) \geq \pi R^2/8$, as required.

## C.2. A uniform estimate for truncated line integrals

Suppose $n \geq 3$. We prove $m(E) \geq (1 - o(1))R^n$. To control overlapping projections, set

$$J_t(U) = \int \min\{1, \mathcal{X}\mathbf{1}_U/t\}\,d\mu.$$

**Lemma C.2 (uniform truncation).** For each $0 < \varepsilon < 1$ there is $t = t(\varepsilon, n) > 0$ such that

$$J_t(U) \geq (1 - \varepsilon)V(U)$$

for every Borel set $U$ with $V(U) \leq 1$.

*Proof.* Write $v = V(U)$ and $\Lambda = \mathcal{X}\mathbf{1}_U$. Lemma C.1 with $c = 1$ and $a = v^{1/n}$, together with (27), gives $\int \Lambda^2\,d\mu \leq C(n)v^{1+1/n}$ for a dimensional constant $C(n)$. Cauchy-Schwarz with weight $\min(1, \Lambda/t)$ yields

$$J_t(U)\left(\int \Lambda^2\,d\mu + t\int \Lambda\,d\mu\right) \geq \left(\int \Lambda\,d\mu\right)^2.$$

In particular $v \leq C(n)(v^{1/n} + t)J_t(U)$. If the lemma fails, fix $\varepsilon$ and choose $t_i \downarrow 0$ and $U_i$ with $J_{t_i}(U_i) < (1 - \varepsilon)V(U_i)$. The preceding estimate bounds their volumes away from zero. Pass to a subsequence with $V(U_i) \to v_0 > 0$ and $J_{t_i}(U_i)$ convergent. We suppress the index $i$ where convenient.

First suppose the sequence lies in a fixed cube up to translations. Translate into that cube, take a subsequence realizing the lower limit and pass to indicators converging weakly in $L^2$ on the cube to $0 \leq f \leq 1$, with $\int f = \omega_n v_0$ and $0 < v_0 \leq 1$.

Their line integrals converge strongly in $L^2(\mu)$. Indeed (27) gives a bounded map $\mathcal{X}$ from $L^2$ of the cube, with Lebesgue measure and zero extension outside, into $L^2(\mu)$. The kernel bound follows by integrating $k$ on a ball of the cube's diameter in either variable. If $\mathcal{X}^*$ denotes its Hilbert space adjoint, $\mathcal{X}^*\mathcal{X}$ has kernel $2k(x - y)/(n\omega_n\omega_d)$. Discarding $|x - y| < b$ gives a Hilbert-Schmidt operator and the discarded part has operator norm $O(b)$ by the integral bound in either variable. Consequently $\mathcal{X}^*\mathcal{X}$ is compact on the cube. Applied to the weakly null differences $h_i = \mathbf{1}_{U_i} - f$, this gives $\|\mathcal{X}h_i\|_2^2 = \langle h_i, \mathcal{X}^*\mathcal{X}h_i\rangle \to 0$.

Pass to a further subsequence converging almost everywhere on lines. By Fatou the lower limit of $J_t$ is at least $\mu\{\mathcal{X}f > 0\}$. Choose a Borel representative with $0 \leq f \leq 1$ vanishing outside the cube. By (27) applied to the absolute difference, changing representatives leaves $\mathcal{X}f$ unchanged on $\mu$-almost every line.

Let $U_0$ be the set of density-one points of $\{f > 0\}$. If a line meets $U_0$ it need not have positive $\mathcal{X}f$, but almost every such line does. Indeed, for each fixed direction, almost every point of the base where the slice integral vanishes is a density point of that zero set. For such a base point, slicing a ball of radius $b$ centered anywhere on its line gives volume at most $2b\,o(b^d) = o(b^n)$ for the intersection with $\{f > 0\}$. The line therefore misses $U_0$. Hence $\mu\{\mathcal{X}f > 0\} \geq m(U_0) \geq v_0^{d/n} \geq v_0$ by Proposition 5.3. Thus for any sequence bounded up to translations with $V(U_i) \to v_0 \in [0, 1]$, the lower limit is at least $v_0^{d/n} \geq v_0$. The case $v_0 = 0$ is immediate.

For the general case fix $0 < \xi < 1$. In each set $U$ select a maximal disjoint family of open unit balls with $V(U \cap B) > \xi$. There are at most $1/\xi$ of them. Remove their concentric triples from $U$, leaving $U'$ with $V(U' \cap B) \leq \xi$ for every unit ball. For $U'$ the potential in (27) is bounded by $n\omega_n(\xi^{1/n} + \xi^{d/n})$. On the unit ball about $x$ use Lemma C.1 with $c = 1$ and $a = \xi^{1/n}$. Outside it average over unit balls as in (28) and use Lemma C.1 with $c = \xi$ and $a = \xi^{-1/n}$. The weighted Cauchy-Schwarz estimate therefore gives

$$V(U') \leq C(n)(t + \xi^{1/n})J_t(U') \leq C(n)(t + \xi^{1/n}),$$

using $J_t(U') \leq J_t(U) \leq 1$ along the violating sequence.

Pass to a subsequence with the number of triples fixed and every pairwise center distance either bounded or tending to infinity. Group centers at bounded distance. The portions of $U$ in the resulting groups are each bounded up to translation. We may assume that their volumes converge. Lines meeting distinct groups have measure tending to zero, since the groups lie in balls of fixed radii whose centers separate, and the directions of common lines lie in shrinking caps. Thus the lower limit of $J_t(U)$ is at least the sum of the limiting normalized volumes of the groups, hence at least $v_0 - C(n)\xi^{1/n}$. For each fixed $\xi$ this bound holds for the same limit of $J_{t_i}(U_i)$. Letting $\xi \downarrow 0$ contradicts the upper bound $(1 - \varepsilon)v_0$. □

## C.3. Averaging over grids

*Completion of the proof of Proposition 9.7.* Assume $m(E) < \infty$, since otherwise the lower bound is immediate. For $0 < \varepsilon < 1$ fix $t$ as in Lemma C.2. Partition space into half-open cubes of side $M > 1$ with shift uniform in $[0, M)^n$. Once $R > \sqrt{n}M$, the pieces $U_i$ of $E$ have $V(U_i) \leq 1$. Put $p_i = \min(1, \mathcal{X}\mathbf{1}_{U_i}/t)$. For each finite subcollection the first two inclusion-exclusion bounds for independent events of probabilities $p_i$ give

$$\mathbf{1}_{\{\ell \cap E \neq \emptyset\}} \geq 1 - \prod_i (1 - p_i) \geq \sum_i p_i - \sum_{i < j} p_i p_j.$$

The sum of the integrated $p_i$ over all pieces is at least $(1 - \varepsilon)R^n$. For the pairs use $p_i \leq \mathcal{X}\mathbf{1}_{U_i}/t$ and (27). The probability that $x, y$ are separated by the grid is at most $\min(1, \sqrt{n}\,|x - y|/M)$. The expected sum of the integrated pair terms is therefore bounded by

$$\frac{C(n)}{t^2} \int_E \int_E k(x - y)\min(1, \sqrt{n}\,|x - y|/M)\,dy\,dx \leq \frac{C(n)}{t^2} R^n (M^{-1} + R^{2-n}).$$

For distances at most $R$, the integral of $|x - y|^{1-d}$ over $E \cap B(x, R)$ is bounded by its integral over the unit ball, by the proof of Lemma C.1 with $|x|^{1-d}$ in place of $k$. For larger distances use (28).

The sum of the single integrals is bounded above by $t^{-1} \int \mathcal{X}\mathbf{1}_E\,d\mu < \infty$, and the expected pair sum is finite by the displayed estimate. We may therefore integrate and average the finite inequalities and use monotone convergence on each sum separately. Dividing by $R^n$, first let $R \to \infty$, then $M \to \infty$ and finally $\varepsilon \downarrow 0$. This proves the claim since $n > 2$ and $t$ was chosen independently of $M$. Raising to the power $n/d$ and dividing by $R^n$ gives the result. □

# Acknowledgements

I thank my family for their patience. I owe a lasting debt to my late mathematics teacher, Amos Matalon, who instilled in me a love of advanced mathematics at an early age, insisted that it be taken seriously, and set me on the path to research. He gave me much more than mathematics, and in many ways I owe him the life I have. Any remaining errors are my own.

## Declarations

**Use of AI tools.** The author posed the problem and developed all mathematical arguments and proofs in this paper. Large language models (OpenAI’s GPT and Anthropic’s Claude) were used as auxiliary tools to assist with bibliographic and prior-art searches, to perform independent mathematical and numerical consistency checks, in drafting and editing the exposition, and to help develop the plotting script for Figure 1. Figure 1 is a deterministic geometric diagram generated programmatically from explicit coordinates and formulas. No figure is AI-generated imagery. All mathematical statements, proofs, code, and text were verified by the author, who takes full responsibility for the content of the paper.

**Funding.** This research received no external funding.

**Competing interests.** The author declares no competing interests.

**Data availability.** This theoretical study uses no empirical datasets. The Python script for Figure 1 is available with the paper at https://doi.org/10.5281/zenodo.25528912. The proofs do not depend on the script or on the numerical checks.